\documentclass[11pt]{amsart}
\usepackage{amsmath,amssymb,amsthm}
\usepackage[margin=1.15in]{geometry}
\usepackage{enumitem}
\usepackage{booktabs}
\usepackage[colorlinks=true,linkcolor=blue,citecolor=blue,urlcolor=blue]{hyperref}

\newtheorem{theorem}{Theorem}[section]
\newtheorem{proposition}[theorem]{Proposition}
\newtheorem{lemma}[theorem]{Lemma}
\newtheorem{corollary}[theorem]{Corollary}
\newtheorem{mainthm}{Theorem}

\theoremstyle{remark}
\newtheorem{remark}[theorem]{Remark}
\newtheorem{example}[theorem]{Example}
\newtheorem{question}[theorem]{Question}

\newcommand{\Riem}{\mathrm{Riem}}
\newcommand{\Scal}{\mathrm{Scal}}
\newcommand{\Ric}{\mathrm{Ric}}
\newcommand{\tr}{\operatorname{tr}}
\newcommand{\im}{\operatorname{Im}}
\newcommand{\Id}{\mathrm{Id}}
\newcommand{\lmax}{\lambda_{\max}}
\newcommand{\lmin}{\lambda_{\min}}
\newcommand{\R}{\mathbb{R}}
\newcommand{\Z}{\mathbb{Z}}
\newcommand{\CP}{\mathbb{CP}}
\newcommand{\HP}{\mathbb{HP}}
\newcommand{\hs}{\mathord{\star}}
\newcommand{\Rplus}{\mathcal{R}^+}
\newcommand{\so}{\mathfrak{so}}
\newcommand{\un}{\mathfrak{u}}
\newcommand{\hol}{\mathfrak{h}}

\title[The Riem invariant in dimensions at least five]{The Riem invariant in dimensions at least five:\\ sharp vanishing, range and maximal metrics}
\author{Mohammed Larbi Labbi}
\date{\today}
\address{Mathematics Department, College of Science, University of  Bahrain, P. O. Box  32038, Bahrain.}
\begin{document}

\begin{abstract}
The invariant $\Riem(M)$ of a closed manifold $M$ is the supremum over all metrics of $\inf_M\Scal/(2\lmax)$, where $\lmax$ is the largest eigenvalue of the curvature operator. We study it in dimensions $n\ge5$. First, $\Riem(M)>\binom k2+\binom{n-k}2$ forces the $k$-th Betti number to vanish, and this threshold is optimal. Second, the functional $g\mapsto\Riem(g)$ takes every value in $(0,\Riem(M))$. Third, we determine the metrics that realize the two resulting upper bounds: if $\pi_1(M)$ is infinite, the metrics with $\Riem(g)=\binom{n-1}2$ are the quotients of $S^{n-1}(r)\times\R$, and if $b_k(M)\ne0$ with $2\le k\le n-2$, the metrics with $\Riem(g)=\binom k2+\binom{n-k}2$ are the quotients of $S^k(r)\times S^{n-k}(r)$. Finally we study the values $\binom{n-m}2$ of the products $S^{n-m}\times T^m$, which are governed by the intermediate curvatures of Brendle, Hirsch and Johne when $n\le7$. In dimensions five and six the maximal metrics are quotients of Riemannian products with a flat factor. In dimension seven we find maximal metrics on $S^4\times T^3$ and $S^3\times T^4$ that are not locally homogeneous and whose curvature operator is not nonnegative. In every dimension $n\ge8$ we show that $\Riem(S^{n-m}\times T^m)>\binom{n-m}2$ for $3\le m\le n-3$.
\end{abstract}

\maketitle

\section{Introduction and results}

\subsection*{The invariant}
Unless stated otherwise, manifolds are closed and connected. Let $(M,g)$ be a Riemannian manifold of dimension $n$, and put $N=\binom n2$. We regard the Riemann tensor as a symmetric operator $R\colon\Lambda^2TM\to\Lambda^2TM$, normalized so that $\langle R(e_i\wedge e_j),e_i\wedge e_j\rangle$ is the sectional curvature of the plane spanned by orthonormal vectors $e_i,e_j$; thus $\Scal=2\tr R$, and $R=\Id$ on the unit sphere. We write $\lmax$ and $\lmin$ for largest and smallest eigenvalues. Following \cite{L}, we set
\[
\Riem(g)=\inf_M\frac{\Scal}{2\lmax}\quad\text{if }\Scal>0,\qquad \Riem(g)=0\quad\text{otherwise},
\]
and $\Riem(M)=\sup_g\Riem(g)$, the supremum being taken over all Riemannian metrics on $M$. For $t\in\R$ the tensor $\Riem_t(g)=\Scal\,\Id-2tR$ of \cite{L} has smallest eigenvalue $\Scal-2t\lmax$, so that $\Riem(g)>t$ means that $\Riem_t(g)$ is positive. A metric $g$ is \emph{$\Riem$-maximal} if $\Riem(g)=\Riem(M)$.

The invariant takes values in $[0,N]$. By \cite{L}, $\Riem(g)=N$ exactly when $g$ has constant positive sectional curvature; no manifold has $\Riem(M)\in(N-2,N)$; the condition $\Riem>t$ is preserved by surgeries of codimension at least $q\ge3$ whenever $t<\binom{q-1}2$; and $\Riem(S^{n-m}\times T^m)=\binom{n-m}2$ for $n\le7$. The companion paper \cite{La4} treats dimension four, where $\Riem(M)\in[0,2]\cup\{3,6\}$ and the $\Riem$-maximal metrics are classified when $\Riem(M)\ge2$. In the present paper $n\ge5$. We study three questions: which values of $\Riem$ are excluded by the Betti numbers, what the range of the functional $g\mapsto\Riem(g)$ is, and which metrics are $\Riem$-maximal.

\subsection*{Betti numbers}
For $0\le k\le n$ let
\[
t_k=t_k(n)=\binom k2+\binom{n-k}2=N-k(n-k).
\]
Then $t_k=t_{n-k}$, and $t_k$ decreases for $0\le k\le n/2$; in particular $t_k\le t_1=\binom{n-1}2$ for $1\le k\le n-1$. On $k$-forms the Weitzenb\"ock formula reads $\Delta=\nabla^*\nabla+W_k$.

\begin{mainthm}\label{thm:vanishing}
Let $(M,g)$ be a Riemannian manifold of dimension $n\ge3$ and $0\le k\le n$. Then at every point
\begin{equation}\label{eq:main}
\lmin(W_k)\ \ge\ \tfrac12\bigl(\Scal-2t_k\lmax\bigr).
\end{equation}
Consequently, if $M$ is closed and $1\le k\le n-1$:
\begin{enumerate}[label=\textup{(\roman*)}]
\item if $\Riem(g)>t_k$, then $b_k(M)=b_{n-k}(M)=0$;
\item if $\Riem(g)\ge t_k$, then every harmonic $k$-form is parallel; if moreover $b_k(M)\ne0$, then $\Scal=2t_k\lmax$ at every point.
\end{enumerate}
In particular $\Riem(M)\le t_k$ whenever $b_k(M)\ne0$, and $\Riem(S^k\times S^{n-k})=t_k$.
\end{mainthm}

For $k=1$ this is \cite[Theorem~C(1)]{L}. For $2\le k\le n/2$, \cite[Theorem~5.1]{L} gives $b_k(M)=0$ under the stronger hypothesis $\Riem(M)>N-\frac12k(n-k)$; Theorem~\ref{thm:vanishing} replaces $\frac12k(n-k)$ by $k(n-k)$, which is optimal (Table~\ref{tab:thresholds}). The proof of \eqref{eq:main} is algebraic. It rests on the identity
\[
W_k=\frac1{2t_k}\left\{\frac{g^{k-2}}{(k-2)!}\,\Riem_{t_k}(g)+\hs\left(\frac{g^{n-k-2}}{(n-k-2)!}\,\Riem_{t_k}(g)\right)\right\}
\]
between double forms, where $\hs$ is the double Hodge star (Proposition~\ref{prop:identity}). If $\lambda$ is the smallest eigenvalue of $\Riem_{t_k}(g)$, the two terms in the braces are at least $\binom k2\lambda$ and $\binom{n-k}2\lambda$, and \eqref{eq:main} follows by adding them.

Upper curvature bounds that force the vanishing of Betti numbers were also studied recently by Li, Matinpour and Petersen \cite{LMP}, in terms of sectional and intermediate Ricci curvatures. Let $\Ric^2$ denote the largest sum $\sec(v,e_1)+\sec(v,e_2)$ for orthonormal $v,e_1,e_2$, so that $\Ric^2\le2\lmax$. For all degrees $1\le k\le n-1$ together, their Corollary~1.2 shows that $\sec<\Scal/((n-1)(n-2))$ implies $b_1=\dots=b_{n-1}=0$ if $n\ge5$; since $\sec\le\lmax$, this contains the case $\Riem(g)>\binom{n-1}2$ of Theorem~\ref{thm:vanishing}. For a single degree $2\le k\le n/2$, their Theorem~1.5 has a hypothesis of the form $\Ric^2\le A_{n,k}\Scal$, which does not follow from $\Riem(g)>t_k$: for instance $A_{5,2}=\frac{13}{76}$, whereas curvature operators with $\Scal>2t_2\lmax$ close to that of $S^2\times S^3$ have $\Ric^2$ close to $\frac14\Scal$.

\begin{table}[ht]
\centering
\begin{tabular}{lcccccccc}
\toprule
$(n,k)$ & $(5,2)$ & $(6,2)$ & $(6,3)$ & $(7,2)$ & $(7,3)$ & $(8,2)$ & $(8,3)$ & $(8,4)$\\
\midrule
\cite[Theorem~5.1]{L} & $7$ & $11$ & $10.5$ & $16$ & $15$ & $22$ & $20.5$ & $20$\\
Theorem~\ref{thm:vanishing}: $t_k(n)$ & $4$ & $7$ & $6$ & $11$ & $9$ & $16$ & $13$ & $12$\\
\bottomrule
\end{tabular}
\medskip
\caption{Lower bounds on $\Riem(M)$ that force $b_k(M)=0$. The values $t_k(n)$ are attained by $S^k\times S^{n-k}$.}
\label{tab:thresholds}
\end{table}

\begin{corollary}\label{cor:general}
Let $n\ge3$.
\begin{enumerate}[label=\textup{(\roman*)}]
\item If a closed $n$-manifold $M$ has $\Riem(M)>\binom{n-1}2$, then $\pi_1(M)$ is finite and $b_k(M)=0$ for $1\le k\le n-1$.
\item A connected sum of finitely many manifolds $S^{k_i}\times S^{n-k_i}$, with $1\le k_i\le n-1$, has $\Riem$ equal to $\min_it_{k_i}$.
\item For $n\ge4$, $\Riem(S^2\times S^{n-2})=1+\binom{n-2}2$ is not of the form $\binom j2$.
\end{enumerate}
\end{corollary}

Part (i) improves \cite[Theorem~C$'$]{L}, whose hypothesis is $\Riem(M)>\binom{n-1}2+1$, and it is optimal by $S^{n-1}\times S^1$; for $n\ge5$ it also follows from \cite[Corollary~1.2]{LMP}. Part (iii) answers the question in the Remark of \cite[Section~6.3]{L}, whether $\Riem$ can take values that are not binomial coefficients $\binom j2$.

\subsection*{The range}
Let $\Rplus(M)$ be the space of metrics of positive scalar curvature on $M$, with the $C^\infty$ topology. The functional $\Riem$ is continuous and positive on $\Rplus(M)$ \cite[Section~6.5]{L}. It is shown there that its range is $\bigl(0,\binom{2j-1}2\bigr]$ on the spheres $S^{2j-1}$, and it is asked whether the range is always an interval with lower end $0$. This is the case.

\begin{mainthm}\label{thm:range}
Let $M$ be a closed manifold of dimension $n\ge3$ that admits metrics of positive scalar curvature. Let $\mathcal C$ be a path component of $\Rplus(M)$ and $R_{\mathcal C}=\sup_{g\in\mathcal C}\Riem(g)$. Then $\{\Riem(g)\colon g\in\mathcal C\}$ equals $(0,R_{\mathcal C}]$ if the supremum is attained in $\mathcal C$, and $(0,R_{\mathcal C})$ otherwise. In particular, $\{\Riem(g)\colon g\in\Rplus(M)\}$ equals $(0,\Riem(M)]$ if $M$ carries a $\Riem$-maximal metric, and $(0,\Riem(M))$ otherwise.
\end{mainthm}

Thus only the upper end of the range carries information, and the question becomes whether $\Riem(M)$ is attained, and by which metrics.

\subsection*{Maximal metrics at the values \texorpdfstring{$\binom{n-1}2$}{C(n-1,2)} and \texorpdfstring{$t_k$}{t\_k}}
At the top value $N$ the $\Riem$-maximal metrics are the metrics of constant curvature. The next theorem treats the values of Theorem~\ref{thm:vanishing}. We write $S^k(r)$ for the round sphere of radius $r$.

\begin{mainthm}\label{thm:rigidity}
Let $(M,g)$ be a closed Riemannian manifold of dimension $n\ge5$.
\begin{enumerate}[label=\textup{(\arabic*)}]
\item Suppose that $\pi_1(M)$ is infinite. Then $\Riem(M)\le\binom{n-1}2$, and $\Riem(g)\ge\binom{n-1}2$ if and only if $(M,g)$ is isometric to a quotient of $S^{n-1}(r)\times\R$ by a discrete group of isometries acting freely and cocompactly.
\item Let $2\le k\le n-2$, and suppose that some finite cover of $M$ has nonzero $k$-th Betti number. Then $\Riem(M)\le t_k$, and $\Riem(g)\ge t_k$ if and only if the universal Riemannian cover of $(M,g)$ is isometric to $S^k(r)\times S^{n-k}(r)$ for some $r>0$.
\end{enumerate}
In both cases the metrics in question are $\Riem$-maximal and locally symmetric.
\end{mainthm}

Part (1) follows from the splitting theorem of Cheeger and Gromoll. It is also contained in \cite[Theorem~1.1 and Corollary~1.2]{LMP}, where the same conclusion is proved for nonflat metrics under the weaker assumption $\sec\le\Scal/((n-1)(n-2))$. Part (2) is new. Its proof analyses the equality case of \eqref{eq:main} for a parallel $k$-form $\omega$: the curvature operator is then $\lmax$ times the orthogonal projection onto the stabilizer of $\omega$ in $\so(n)$, and this stabilizer is the fixed point algebra of an involution of $\so(n)$. In dimension four the same analysis leaves room for the Fubini--Study metric of $\CP^2$ \cite{La4}; for $n\ge5$ the K\"ahler case is excluded by the bound $\Scal\le n\lmax$ for K\"ahler metrics.

\begin{corollary}\label{cor:maximal}
Let $n\ge5$.
\begin{enumerate}[label=\textup{(\alph*)}]
\item For $2\le k\le n-2$, a metric $g$ on $S^k\times S^{n-k}$ is $\Riem$-maximal if and only if $(S^k\times S^{n-k},g)$ is isometric to $S^k(r)\times S^{n-k}(r)$ for some $r>0$.
\item For $r\ge2$ and $2\le k\le n-2$, the connected sum $\#_r(S^k\times S^{n-k})$ has $\Riem=t_k$ and carries no $\Riem$-maximal metric.
\item For $r\ge2$, the connected sum $\#_r(S^{n-1}\times S^1)$ has $\Riem=\binom{n-1}2$ and carries no $\Riem$-maximal metric.
\end{enumerate}
\end{corollary}

Part (a) extends to all dimensions the rigidity of $S^2(r)\times S^2(r)$ proved in \cite{La4}, and part (c) improves \cite[Corollary~C(c)]{L}, where $r\ge n$ is assumed. If $n\ne2k$, the $\Riem$-maximal metrics in (a) are not Einstein, although $S^k\times S^{n-k}$ carries Einstein metrics of positive scalar curvature (Remark~\ref{rem:einstein}).

\subsection*{The values \texorpdfstring{$\binom{n-m}2$}{C(n-m,2)}: dimensions five, six, seven, and beyond}
For $1\le m\le n-1$, the $m$-intermediate curvature $C_m$ of Brendle, Hirsch and Johne \cite{BHJ} interpolates between the Ricci curvature ($m=1$) and half the scalar curvature ($m=n-1$). A metric with $\Riem(g)>\binom{n-m}2$ has $C_m>0$ \cite[Theorem~2.2]{L}, and by \cite{BHJ} a product $X^{n-m}\times T^m$ carries no metric with $C_m>0$ if $n\le7$. This gives $\Riem(S^{n-m}\times T^m)=\binom{n-m}2$ for $n\le7$ \cite[Theorem~E]{L}. The next theorem describes the maximal metrics and shows that the three dimensions $5$, $6$, $7$ behave differently from each other and from the higher ones. We write $g_0$ for a flat metric on the torus and $g_{S^k}$ for the round metric of curvature $1$.

\begin{mainthm}\label{thm:tori}
Let $n\ge5$.
\begin{enumerate}[label=\textup{(\arabic*)}]
\item \textup{(Dimensions $n\le7$.)} Let $1\le m\le n-2$, let $X$ be a closed orientable manifold of dimension $n-m$, and let $N$ be a closed orientable $n$-manifold that admits a map of nonzero degree to $X\times T^m$. Then $\Riem(N)\le\binom{n-m}2$.
\item \textup{(Dimensions $5$ and $6$.)} In the situation of \textup{(1)}, assume that $n=5$, or that $n=6$ and $N=X\times T^m$. A metric $g$ on $N$ satisfies $\Riem(g)\ge\binom{n-m}2$ if and only if $(N,g)$ is isometrically covered by $S^{n-m}(r)\times\R^m$ when $n-m\ge3$, and by a Riemannian product $(S^2,h)\times\R^{n-2}$ with a metric $h$ of positive Gauss curvature when $n-m=2$.
\item \textup{(Dimension $7$.)} Let $F$ be a positive function on a flat torus. For every sufficiently small $\varepsilon>0$, the metrics
\[
F^{-4}g_0+\varepsilon^2F^2g_{S^4}\ \text{ on }\ T^3\times S^4\qquad\text{and}\qquad F^{-2}g_0+\varepsilon^2F^2g_{S^3}\ \text{ on }\ T^4\times S^3
\]
satisfy $\Scal=2\binom k2\lmax$ at every point, with $k=4$ and $k=3$ respectively. They are $\Riem$-maximal. If $F$ is not constant, they are not locally homogeneous and their curvature operator has negative eigenvalues.
\item \textup{(Dimensions $n\ge8$.)} For $3\le m\le n-3$,
\[
\Riem(S^{n-m}\times T^m)>\binom{n-m}2 .
\]
More generally, $\Riem(B\times S^k)>\binom k2$ for every closed manifold $B$ of dimension $m\ge3$ and every integer $k>2(m-1)/(m-2)$.
\end{enumerate}
\end{mainthm}

Parts (1) and (2) are consequences of the theorems of Brendle--Hirsch--Johne \cite{BHJ}, Chu--Kwong--Lee \cite{CKL} and Xu \cite{Xu} on intermediate curvature. In dimensions five and six, the bound of (1) also holds for products of spheres with arbitrary closed aspherical manifolds (Remark~\ref{rem:aspherical}). The metrics in (3) are those used by Xu \cite[Theorem~1.4]{Xu} to show that these theorems are sharp with respect to the dimension, and the metrics in (4) are of the same kind; what we add is that, for small $\varepsilon$, they are extremal for the much stronger condition $\Riem\ge\binom k2$ (Lemma~\ref{lem:warped}). Three consequences are worth stating.
\begin{itemize}[leftmargin=2em]
\item The question in \cite[Section~2.2.1]{L}, whether $\Riem(N\times T^m)\le\binom{n-m}2$ for all $n\ge8$, has a negative answer for every $n\ge8$ and every $3\le m\le n-3$.
\item The refined macroscopic dimension conjecture of \cite[Section~2.2.4]{L} fails in every dimension $n\ge8$ (Remark~\ref{rem:macro}).
\item $\Riem$-maximal metrics need not be locally symmetric, and their curvature operator need not be nonnegative. In dimensions five and six all the maximal metrics found in this paper are locally symmetric or locally products with a flat factor; dimension seven is the first one where this fails.
\end{itemize}
Table~\ref{tab:levels} lists the values of $\Riem$ that are known in dimensions $5$, $6$ and $7$.

\begin{table}[ht]
\centering
\renewcommand{\arraystretch}{1.3}
\begin{tabular}{llccc}
\toprule
value & realized by & $n=5$ & $n=6$ & $n=7$\\
\midrule
$\binom n2$ & $S^n/\Gamma$ & $10$ & $15$ & $21$\\
$\binom{n-1}2=t_1$ & $S^{n-1}\times S^1$ & $6$ & $10$ & $15$\\
$t_2$ & $S^2\times S^{n-2}$ & $4$ & $7$ & $11$\\
$t_3$ & $S^3\times S^{n-3}$ & & $6$ & $9$\\
$\binom{n-2}2$ & $S^{n-2}\times T^2$ & $3$ & $6$ & $10$\\
$\binom{n-3}2$ & $S^{n-3}\times T^3$ & $1$ & $3$ & $6$\\
$\binom{n-4}2$ & $S^{n-4}\times T^4$ & & $1$ & $3$\\
$\binom{n-5}2$ & $S^{n-5}\times T^5$ & & & $1$\\
\bottomrule
\end{tabular}
\medskip
\caption{Values of $\Riem$ in dimensions $5$, $6$, $7$. A metric with $\Riem>\binom n2-4$, that is, $\Riem>6$, $11$, $17$ respectively, has positive isotropic curvature (Lemma~\ref{lem:partial}); see also Proposition~\ref{prop:threshold}.}
\label{tab:levels}
\end{table}

\subsection*{Organization}
Section~\ref{sec:prelim} contains the pointwise inequalities and the results from the literature that we use. Theorem~\ref{thm:vanishing} is proved in Section~\ref{sec:vanishing}, Theorem~\ref{thm:range} in Section~\ref{sec:range}, Theorem~\ref{thm:rigidity} in Section~\ref{sec:rigidity} and Theorem~\ref{thm:tori} in Section~\ref{sec:tori}. Section~\ref{sec:questions} contains remarks and open questions.
\subsection*{AI disclosure.} The author used Large language models (LLMs) as an assistive tool in the development of the paper. The author takes full responsibility for all mathematical arguments and results.
\section{Preliminaries}\label{sec:prelim}

\subsection{Curvature operators}
Let $V$ be a Euclidean space of dimension $n$, with orthonormal basis $(e_i)$, and give $\Lambda^\bullet V$ the inner product for which the $e_{i_1}\wedge\dots\wedge e_{i_k}$, $i_1<\dots<i_k$, are orthonormal. For $\Xi\in\Lambda^2V$ let $\rho(\Xi)$ be the skew-symmetric endomorphism of $V$ given by $\rho(e_a\wedge e_b)v=\langle e_a,v\rangle e_b-\langle e_b,v\rangle e_a$; thus $\rho\colon\Lambda^2V\to\so(V)$ is an isomorphism, and we use it to regard $\Lambda^2V$ as the Lie algebra $\so(V)$. We keep writing $\rho(\Xi)$ for the extension to $\Lambda^\bullet V$ as a derivation. An \emph{algebraic curvature operator} is a symmetric operator $R$ on $\Lambda^2V$ satisfying the first Bianchi identity. We write $R_{ijkl}=\langle R(e_i\wedge e_j),e_k\wedge e_l\rangle$ and $\sec(e_i,e_j)=R_{ijij}$, and we regard the Ricci tensor, $\langle\Ric\,x,y\rangle=\sum_i\langle R(e_i\wedge x),e_i\wedge y\rangle$, as a symmetric endomorphism of $V$; then $\Scal=\tr\Ric=2\tr R$. For a symmetric endomorphism $h$ of $V$ let $D_h$ be the symmetric operator on $\Lambda^2V$ given by
\[
D_h(x\wedge y)=hx\wedge y+x\wedge hy .
\]
If $(e_i)$ diagonalizes $h$, with eigenvalues $h_i$, then $D_h(e_i\wedge e_j)=(h_i+h_j)\,e_i\wedge e_j$. Hence $D_{\Id}=2\Id$ and $\tr D_h=(n-1)\tr h$; moreover, if $n\ge3$, then $D_h=0$ only for $h=0$.

On a Riemannian manifold $(M,g)$, the curvature endomorphism $R(x,y)$ of $T_pM$ is $\pm\rho(R(x\wedge y))$. By the Ambrose--Singer theorem \cite[10.58]{Be}, the holonomy algebra $\hol_p\subset\so(T_pM)=\Lambda^2T_pM$ contains the image of the curvature operator at $p$, and every parallel differential form is annihilated by $\rho(\Xi)$ for all $\Xi\in\hol_p$.

\subsection{Pointwise inequalities}
Let $1\le m\le n-1$. The \emph{$m$-intermediate curvature} of Brendle, Hirsch and Johne \cite{BHJ} of orthonormal vectors $e_1,\dots,e_m$ is
\[
C_m(e_1,\dots,e_m)=\sum_{p=1}^m\sum_{q=p+1}^n\sec(e_p,e_q),
\]
where $(e_1,\dots,e_n)$ is any orthonormal basis extending $e_1,\dots,e_m$. Thus $C_1$ is the Ricci curvature, $C_2$ is the bi-Ricci curvature and $C_{n-1}=\frac12\Scal$. For an orthonormal $4$-frame, the isotropic curvature is
\[
K(e_1,e_2,e_3,e_4)=R_{1313}+R_{1414}+R_{2323}+R_{2424}-2R_{1234},
\]
and a Riemannian manifold of dimension $n\ge4$ has \emph{positive isotropic curvature} if $K>0$ for all orthonormal $4$-frames \cite{MM}.

\begin{lemma}\label{lem:partial}
Let $R$ be an algebraic curvature operator on $V$, and let $(e_1,\dots,e_n)$ be an orthonormal basis.
\begin{enumerate}[label=\textup{(\alph*)}]
\item For $1\le m\le n-1$, $C_m(e_1,\dots,e_m)\ \ge\ \frac12\Scal-\binom{n-m}2\lmax$.
\item If $n\ge4$, then $K(e_1,e_2,e_3,e_4)\ \ge\ \frac12\Scal-(N-4)\lmax$.
\end{enumerate}
Consequently, for $1\le m\le n-2$, a metric with $\Riem(g)\ge\binom{n-m}2$ has $C_m\ge0$, and $C_m>0$ if the inequality is strict; in particular $\Riem(g)\ge\binom{n-1}2$ implies $\Ric\ge0$, and $\Riem(g)>\binom{n-1}2$ implies $\Ric>0$. A metric with $\Riem(g)>N-4$ has positive isotropic curvature.
\end{lemma}

\begin{proof}
The $N$ sectional curvatures $\sec(e_p,e_q)$, $p<q$, add up to $\tr R=\frac12\Scal$, and each of them is at most $\lmax$.

(a) $C_m(e_1,\dots,e_m)$ is the sum of all of them except the $\binom{n-m}2$ ones with $m<p<q$.

(b) Let $P$ be the span of $e_1,\dots,e_4$, with the orientation defined by this frame, and let $R_P$ be the symmetric operator on $\Lambda^2P$ defined by $\langle R_P\,\xi,\eta\rangle=\langle R\,\xi,\eta\rangle$ for $\xi,\eta\in\Lambda^2P$. Its components are the $R_{ijkl}$ with $i,j,k,l\le4$, so it is an algebraic curvature operator on $P$. The $2$-forms $\alpha=e_1\wedge e_3-e_2\wedge e_4$, $\beta=e_1\wedge e_4+e_2\wedge e_3$ and $\gamma=e_1\wedge e_2+e_3\wedge e_4$ form an orthogonal basis of the self-dual forms $\Lambda^+P$, each of norm $\sqrt2$, and the first Bianchi identity gives $K=\langle R\alpha,\alpha\rangle+\langle R\beta,\beta\rangle$. It also gives $\tr(R_P|_{\Lambda^+P})=\tr(R_P|_{\Lambda^-P})=\frac12\tr R_P$, since the difference of the two traces is $2(R_{1234}+R_{1342}+R_{1423})=0$. Hence
\[
K=\tr R_P-\langle R\gamma,\gamma\rangle\ \ge\ \tr R_P-2\lmax .
\]
Finally $\tr R_P$ is the sum of the six sectional curvatures $\sec(e_p,e_q)$ with $p<q\le4$, so that $\tr R_P\ge\frac12\Scal-(N-6)\lmax$.

The consequences follow because $\Riem(g)\ge t>0$ means that $\Scal>0$ and $\Scal\ge2t\lmax$ at every point.
\end{proof}

Part (a) is \cite[Proposition~2.1 and Theorem~2.2]{L}. The constant $N-4$ in (b) is optimal for algebraic curvature operators. Let $P=\operatorname{span}(e_1,\dots,e_4)$, and let $R$ be diagonal in the basis $(e_i\wedge e_j)_{i<j}$, with eigenvalue $0$ on $e_1\wedge e_3$, $e_1\wedge e_4$, $e_2\wedge e_3$, $e_2\wedge e_4$ and eigenvalue $1$ on all the others. On $\Lambda^2P$ this is the curvature operator of $S^2\times S^2$, and $R$ satisfies the first Bianchi identity, being $\Id_{\Lambda^2V}-\Id_{\Lambda^2P}+R_{S^2\times S^2}$. Here $\lmax=1$, $\frac12\Scal=\tr R=N-4$ and $K(e_1,e_2,e_3,e_4)=0$, so (b) is an equality.

\begin{lemma}\label{lem:holonomy}
Let $(M,g)$ be a Riemannian $n$-manifold, $p\in M$, and assume $\lmax>0$ at $p$.
\begin{enumerate}[label=\textup{(\alph*)}]
\item $\Scal\le2\dim(\hol_p)\,\lmax$ at $p$.
\item If a neighbourhood of $p$ is a Riemannian product of manifolds of dimensions $n_1,\dots,n_s$, with curvature operators $R_1,\dots,R_s$ at $p$, then $\Scal\le2\sum_i\binom{n_i}2\lmax$ at $p$, and equality holds if and only if $R_i=\lmax\Id$ for every $i$ with $n_i\ge2$.
\item If $g$ is a K\"ahler metric \textup{(}$n$ even, $n\ge4$\textup{)}, then $\Scal\le n\,\lmax$.
\end{enumerate}
\end{lemma}

\begin{proof}
(a) The image of $R$ lies in $\hol_p$, so $R$ has rank at most $\dim\hol_p$, and each of its eigenvalues is at most $\lmax$. (b) The curvature operator is $R=R_1\oplus\dots\oplus R_s\oplus0$ with respect to the decomposition of $\Lambda^2T_pM$ into the spaces $\Lambda^2T_pM_i$ and the mixed $2$-forms, and $\tr R_i\le\binom{n_i}2\lmax(R_i)\le\binom{n_i}2\lmax$. (c) Let $\omega$ be the K\"ahler form and $(e_1,Je_1,\dots,e_{n/2},Je_{n/2})$ a unitary frame. Then $\omega=\sum_ie_i\wedge Je_i$ has $|\omega|^2=n/2$, and $R\omega$ is the Ricci form, so that $\langle R\omega,\omega\rangle=\sum_i\Ric(Je_i,Je_i)=\frac12\Scal$. Hence $\lmax\ge\langle R\omega,\omega\rangle/|\omega|^2=\Scal/n$.
\end{proof}

Parts (b) and (c) are also proved in \cite{La4}, where it is shown in addition that a K\"ahler metric with $\Scal=n\lmax$ everywhere is K\"ahler--Einstein; the Fubini--Study metric of $\CP^{n/2}$ realizes equality \cite[Example~1.1(4)]{L}.

\subsection{The threshold \texorpdfstring{$N-4$}{N-4} on closed manifolds}
By Lemma~\ref{lem:partial}(b), a metric with $\Riem(g)>N-4$ has positive isotropic curvature. In dimension four the manifold $S^2\times S^2$ has $\Riem=2=N-4$ and carries no metric of positive isotropic curvature. For $n\ge5$ the situation is different.

\begin{proposition}\label{prop:threshold}
Let $n\ge5$. A closed $n$-manifold that carries a metric with $\Riem(g)\ge N-4$ admits a metric of positive isotropic curvature.
\end{proposition}

We use the following fact on the Lie algebra $\so(n)$.

\begin{lemma}\label{lem:subalgebra}
Let $n\ge5$, and let $\hol$ be a proper subalgebra of $\so(n)$. Then $\dim\hol\le\binom{n-1}2$. If $n=5$ and $\dim\hol=6$, then $\hol$ annihilates a line of $\R^5$.
\end{lemma}

\begin{proof}
Let $H\subset SO(n)$ be the closure of the connected subgroup with Lie algebra $\hol$. That subgroup is normal in $H$, and $SO(n)$ is simple; so $H\ne SO(n)$, and we may assume that $\hol$ is the Lie algebra of $H$. Let $d=\dim SO(n)/H$. Since $\so(n)$ is simple, $SO(n)$ acts on $SO(n)/H$ with discrete kernel, by isometries of an invariant metric. Hence $\binom n2\le\frac12d(d+1)$, which gives $d\ge n-1$ and $\dim\hol\le\binom n2-(n-1)=\binom{n-1}2$.

Let $n=5$ and $\dim\hol=6$, so that $d=4$. The isotropy representation of $\hol$ on the $4$-dimensional tangent space is faithful, hence $\hol\cong\so(4)\cong\so(3)\oplus\so(3)$. If $\R^5$ were irreducible under $\hol$, so would be $\mathbb C^5$, because the dimension is odd. Then $\mathbb C^5=W_1\otimes W_2$ with irreducible representations $W_1$, $W_2$ of the two summands, and one of them would be trivial, as $5$ is prime; this contradicts $\hol\subset\so(5)$. So $\hol$ preserves a subspace of dimension $j\in\{1,2\}$, and $\hol\subset\so(j)\oplus\so(5-j)$. For $j=2$ the right-hand side has dimension $4$, so $j=1$.
\end{proof}

\begin{proof}[Proof of Proposition~\ref{prop:threshold}]
Let $\Riem(g)\ge N-4$, and suppose that $M$ admits no metric of positive isotropic curvature. By Lemma~\ref{lem:partial}(b), $g$ has nonnegative isotropic curvature. Let $g(t)$, $t\in[0,T)$, be the solution of the Ricci flow with $g(0)=g$. It has nonnegative isotropic curvature \cite{BS09} and positive scalar curvature. Let $t\in(0,T)$. By assumption $K=0$ for some orthonormal $4$-frame of $g(t)$ at some point $p$, and by \cite[Proposition~8]{BS08} the set of these frames is invariant under parallel transport. If the holonomy algebra $\hol$ of $g(t)$ were $\so(n)$, then $K$ would vanish on all $4$-frames at $p$, since $SO(n)$ is transitive on them for $n\ge5$. Averaging over all frames, the term $R_{1234}$ cancels and we would get $\Scal=0$ at $p$, a contradiction. So $\hol$ is a proper subalgebra, and by Lemma~\ref{lem:holonomy}(a) and Lemma~\ref{lem:subalgebra},
\[
\Scal\le2\dim(\hol)\,\lmax\le2\tbinom{n-1}2\lmax\qquad\text{for }g(t).
\]
Letting $t\to0$, we obtain $\Scal\le2\binom{n-1}2\lmax$ for $g$, whereas $\Scal\ge2(N-4)\lmax>0$. Since $N-4-\binom{n-1}2=n-5$, this is a contradiction for $n\ge6$.

Let $n=5$, so that $N-4=\binom{n-1}2=6$. If $\dim\hol\le5$ for a sequence of times tending to $0$, the same argument gives $\Scal\le10\lmax$ for $g$, a contradiction. Hence $\dim\hol=6$ for all small $t>0$, and by Lemma~\ref{lem:subalgebra} the lift of $g(t)$ to the universal cover has a parallel line field. The orthogonal projections onto these line fields have norm $1$, so for a sequence $t_i\to0$ they converge to a parallel projection of rank one for the lift of $g$. The universal Riemannian cover of $(M,g)$ is therefore a product $Y\times\R$ with $\dim Y=4$. As $\Scal\ge12\lmax$, Lemma~\ref{lem:holonomy}(b) shows that the curvature operator of $Y$ is $\lmax\Id$, and $Y=S^4(r)$ by Schur's lemma. But for a unit vector $e$ tangent to $\R$ and an orthonormal frame, $S^4(r)\times\R$ has $r^2K=4-2\sum_{i\le4}\langle e_i,e\rangle^2\ge2$, so $g$ itself has positive isotropic curvature, a contradiction.
\end{proof}

\begin{example}[Berger metrics on $S^5$]\label{ex:berger}
In Proposition~\ref{prop:threshold} the metric $g$ itself need not have positive isotropic curvature. Let $g_\lambda$ be the metric on $S^5$ obtained from the round metric of curvature $1$ by multiplying the metric on the fibres of the Hopf fibration $S^5\to\CP^2$ by $\lambda>0$. Let $H$ be the horizontal space at a point, $J$ its complex structure, $\omega$ the K\"ahler form and $\xi$ the unit vertical vector. By O'Neill's formulas \cite[Chapter~9]{Be}, the curvature operator is multiplication by $\lambda$ on $\xi\wedge H$, and on $\Lambda^2H$ it is
\[
x\wedge y\ \longmapsto\ x\wedge y+(1-\lambda)\bigl(Jx\wedge Jy+2\langle Jx,y\rangle\,\omega\bigr),
\]
where $\omega=\sum_ae_a\wedge Je_a$ for a unitary basis $(e_1,e_2)$ of $H$. Its eigenvalues are
\[
6-5\lambda\ \text{ (once, on $\omega$)},\qquad 2-\lambda\ \text{ (three times)},\qquad \lambda\ \text{ (six times)} .
\]
For $\lambda\ge1$ we get $\lmax=\lambda$ and $\Riem(g_\lambda)=\frac{12}\lambda-2$ as long as this is positive. A horizontal frame for which $\alpha$ in the proof of Lemma~\ref{lem:partial} is $\pm\omega$ has $K=2(6-5\lambda)+2\lambda=12-8\lambda$. So $g_{3/2}$ satisfies $\Riem(g_{3/2})=6=N-4$ and does not have positive isotropic curvature, and for $\lambda>\frac32$ close to $\frac32$, $\Riem(g_\lambda)$ is as close to $6$ as we like while $K$ takes negative values. Hence, in dimension five, the constant $N-4$ is optimal in the statement that $\Riem(g)>N-4$ implies positive isotropic curvature.
\end{example}

\subsection{Results from the literature}

\begin{theorem}[\cite{L}]\label{thm:L}
Let $M$ be a closed manifold of dimension $n\ge3$.
\begin{enumerate}[label=\textup{(\alph*)}]
\item A metric $g$ on $M$ satisfies $\Riem(g)=N$ if and only if it has constant positive sectional curvature \cite[Example~1.1(1)]{L}.
\item If $\Riem(M)>N-2$, then $M$ carries a metric of constant positive sectional curvature, and $\Riem(M)=N$ \cite[Theorem~D]{L}.
\item Let $3\le q\le n$ and $0\le t<\binom{q-1}2$. If $M$ is obtained by surgeries of codimension at least $q$ from a closed, not necessarily connected, manifold that carries a metric with $\Riem>t$, then $M$ carries a metric with $\Riem>t$ \cite[Theorem~4.1]{L}. In particular
\begin{equation}\label{eq:sum}
\Riem(M_1\#M_2)\ \ge\ \min\bigl\{\Riem(M_1),\Riem(M_2),\tbinom{n-1}2\bigr\}.
\end{equation}
\item $\Riem(M_1\times M_2)\ge\max\{\Riem(M_1),\Riem(M_2)\}$ \cite[Proposition~1.1]{L}.
\end{enumerate}
\end{theorem}

Part (b) rests on the theorem of B\"ohm and Wilking \cite{BW}, since $\Riem(g)>N-2$ implies that the curvature operator is $2$-positive.

\begin{theorem}[Cheeger--Gromoll \cite{CG}]\label{thm:CG}
The universal Riemannian cover of a compact manifold with nonnegative Ricci curvature is isometric to a product $Y\times\R^j$, where $Y$ is compact.
\end{theorem}

\begin{theorem}[Micallef--Moore \cite{MM}]\label{thm:MM}
A compact manifold $M$ of dimension $n\ge4$ with positive isotropic curvature satisfies $\pi_j(M)=0$ for $2\le j\le n/2$. If $M$ is simply connected, it is homeomorphic to a sphere.
\end{theorem}

\begin{theorem}[Brendle--Hirsch--Johne {\cite[Theorem~1.5]{BHJ}}]\label{thm:BHJ}
Let $n\le7$ and $1\le m\le n-1$. Let $N$ be a closed orientable $n$-manifold that admits a map of nonzero degree to $X\times T^m$, where $X$ is a closed orientable manifold of dimension $n-m$. Then $N$ carries no metric with $C_m>0$.
\end{theorem}

\begin{theorem}[Chu--Kwong--Lee {\cite[Theorem~1.1]{CKL}}; Xu {\cite[Theorem~1.6]{Xu}} for $n=6$]\label{thm:CKL}
In the situation of Theorem~\ref{thm:BHJ}, assume that $n\le5$, or that $n=6$ and $N=X\times T^m$. If a metric $g$ on $N$ has $C_m\ge0$, then $(N,g)$ is isometrically covered by a Riemannian product $Y\times\R^m$, where $Y$ is a compact manifold of dimension $n-m$ and $\R^m$ is flat.
\end{theorem}

\section{The sharp vanishing theorem}\label{sec:vanishing}

\subsection{A formula for the Weitzenb\"ock term}
We use double forms \cite{La05}. A symmetric operator on $\Lambda^kV$ is identified with a symmetric $(k,k)$ double form, that is, an element of $\Lambda^kV^*\otimes\Lambda^kV^*$. The product is $(\theta_1\otimes\theta_2)(\theta_3\otimes\theta_4)=(\theta_1\wedge\theta_3)\otimes(\theta_2\wedge\theta_4)$, and the double Hodge star is $\hs(\theta_1\otimes\theta_2)=\hs\theta_1\otimes\hs\theta_2$. The form $\frac{g^k}{k!}$ is the identity of $\Lambda^kV$, and $\hs\frac{g^k}{k!}=\frac{g^{n-k}}{(n-k)!}$ \cite[Corollary~4.2]{La05}. Negative powers of $g$ are zero by convention. For an algebraic curvature operator $R$ and $t\in\R$, the operator $\Riem_t=\Scal\,\Id-2tR$ is the double form $\frac12\Scal\,g^2-2tR$. The Weitzenb\"ock term on $\Lambda^kV$ is
\begin{equation}\label{eq:Wk}
W_k=\frac{g^{k-1}}{(k-1)!}\,\Ric-2\,\frac{g^{k-2}}{(k-2)!}\,R
\end{equation}
\cite[Main Theorem]{La15}; thus $W_0=0$ and $W_1=\Ric$.

\begin{proposition}\label{prop:identity}
Let $R$ be an algebraic curvature operator on $V$, $n\ge3$, and let $0\le k\le n-2$. Then
\begin{equation}\label{eq:identity}
W_k=\frac1{2t_k}\left\{\frac{g^{k-2}}{(k-2)!}\,\Riem_{t_k}+\hs\left(\frac{g^{n-k-2}}{(n-k-2)!}\,\Riem_{t_k}\right)\right\}.
\end{equation}
\end{proposition}

\begin{proof}
By \cite[Theorem~4.1]{La05}, applied to the $(2,2)$ form $R$,
\[
\hs\left(\frac{g^{n-k-2}}{(n-k-2)!}\,R\right)=\frac{g^{k-2}}{(k-2)!}\,R-\frac{g^{k-1}}{(k-1)!}\,\Ric+\frac{\Scal}2\,\frac{g^k}{k!} .
\]
Together with \eqref{eq:Wk} this gives
\begin{equation}\label{eq:identityR}
W_k=\frac{\Scal}2\,\frac{g^k}{k!}-\frac{g^{k-2}}{(k-2)!}\,R-\hs\left(\frac{g^{n-k-2}}{(n-k-2)!}\,R\right).
\end{equation}
It remains to compute the right-hand side of \eqref{eq:identity}. Recall that $\Riem_{t_k}=\Scal\,\frac{g^2}2-2t_kR$. For the scalar parts we use
\[
\frac{g^{k-2}}{(k-2)!}\cdot\frac{g^2}2=\binom k2\frac{g^k}{k!}
\qquad\text{and}\qquad
\hs\left(\frac{g^{n-k-2}}{(n-k-2)!}\cdot\frac{g^2}2\right)=\binom{n-k}2\,\hs\frac{g^{n-k}}{(n-k)!}=\binom{n-k}2\frac{g^k}{k!} ;
\]
for $k\le1$ both sides of the first equality are zero. Hence the two terms in the braces of \eqref{eq:identity} are
\begin{align*}
\frac{g^{k-2}}{(k-2)!}\,\Riem_{t_k}&=\binom k2\Scal\,\frac{g^k}{k!}-2t_k\,\frac{g^{k-2}}{(k-2)!}\,R,\\
\hs\left(\frac{g^{n-k-2}}{(n-k-2)!}\,\Riem_{t_k}\right)&=\binom{n-k}2\Scal\,\frac{g^k}{k!}-2t_k\,\hs\left(\frac{g^{n-k-2}}{(n-k-2)!}\,R\right).
\end{align*}
Since $\binom k2+\binom{n-k}2=t_k$, their sum is
\[
2t_k\left\{\frac{\Scal}2\,\frac{g^k}{k!}-\frac{g^{k-2}}{(k-2)!}\,R-\hs\left(\frac{g^{n-k-2}}{(n-k-2)!}\,R\right)\right\}=2t_k\,W_k ,
\]
by \eqref{eq:identityR}. Here $t_k>0$, because $n-k\ge2$. Dividing by $2t_k$, we obtain \eqref{eq:identity}.
\end{proof}

For $n=4$ and $k=2$ this is the formula $W_2=\frac14(\Riem_2+\hs\Riem_2)$ used in \cite{La4}. The sum $t_k=\binom k2+\binom{n-k}2$ appears because the two terms contribute $\binom k2$ and $\binom{n-k}2$ to the scalar part. The last double form in \eqref{eq:identityR} is the $k$-curvature tensor of \cite[Section~5.1]{La05}: its value on a decomposable unit $k$-vector $e_1\wedge\dots\wedge e_k$ is the sum of the sectional curvatures $\sec(e_i,e_j)$, $k<i<j\le n$, of the orthogonal complement. The proof of \cite[Theorem~5.1]{L} uses only the first term of \eqref{eq:identity}, and estimates the rest of $W_k$ through the eigenvalues of the Ricci tensor, which is not sharp.

\begin{lemma}\label{lem:positive}
Let $Q=\sum_\alpha\nu_\alpha\,\Xi_\alpha\otimes\Xi_\alpha$ be a symmetric operator on $\Lambda^2V$, with $\Xi_\alpha\in\Lambda^2V$, and let $\iota_\Xi$ denote the adjoint of $\Xi\wedge\cdot$ on $\Lambda^\bullet V$. For $\varphi\in\Lambda^kV$, $0\le k\le n-2$,
\[
\Bigl\langle\tfrac{g^{k-2}}{(k-2)!}Q\,\varphi,\varphi\Bigr\rangle=\sum_\alpha\nu_\alpha|\iota_{\Xi_\alpha}\varphi|^2,\qquad
\Bigl\langle\hs\bigl(\tfrac{g^{n-k-2}}{(n-k-2)!}Q\bigr)\varphi,\varphi\Bigr\rangle=\sum_\alpha\nu_\alpha|\Xi_\alpha\wedge\varphi|^2 .
\]
In particular both double forms are nonnegative if $Q\ge0$.
\end{lemma}

\begin{proof}
Since $\frac{g^{j}}{j!}=\sum_{|I|=j}e_I\otimes e_I$, we have $\frac{g^j}{j!}(\Xi\otimes\Xi)=\sum_{|I|=j}(\Xi\wedge e_I)\otimes(\Xi\wedge e_I)$, whose value on $(\varphi,\varphi)$ is $\sum_I\langle e_I,\iota_\Xi\varphi\rangle^2=|\iota_\Xi\varphi|^2$. This is the first formula. The second one follows from the first applied to $\hs\varphi$, because $(\hs\omega)(\varphi,\varphi)=\omega(\hs\varphi,\hs\varphi)$ and $\iota_\Xi\hs\varphi=\pm\hs(\Xi\wedge\varphi)$.
\end{proof}

\subsection{Proof of Theorem~\ref{thm:vanishing} and of Corollary~\ref{cor:general}}

\begin{proof}[Proof of Theorem~\ref{thm:vanishing}]
The Hodge star commutes with $\Delta$ and with $\nabla$, so it conjugates $W_k$ into $W_{n-k}$; since $t_k=t_{n-k}$ and $n\ge3$, we may assume $k\le n-2$ in the proof of \eqref{eq:main}. Let $\lambda=\Scal-2t_k\lmax$ be the smallest eigenvalue of $\Riem_{t_k}$. Then $\Riem_{t_k}-\lambda\,\frac{g^2}2\ge0$, and by Lemma~\ref{lem:positive} both terms in the braces of \eqref{eq:identity} can only decrease if $\Riem_{t_k}$ is replaced by $\lambda\,\frac{g^2}2$. After this replacement they are $\binom k2\lambda\frac{g^k}{k!}$ and $\binom{n-k}2\lambda\frac{g^k}{k!}$, with sum $t_k\lambda\,\Id$. Hence $W_k\ge\frac12\lambda\,\Id$, which is \eqref{eq:main}.

Let now $M$ be closed and $1\le k\le n-1$. If $\Riem(g)\ge t_k$, then $\Scal\ge2t_k\lmax$ everywhere, so $W_k\ge0$ by \eqref{eq:main}, and $W_k>0$ everywhere if $\Riem(g)>t_k$. For a harmonic $k$-form $\omega$, the Weitzenb\"ock formula gives
\[
0=\int_M|\nabla\omega|^2+\int_M\langle W_k\,\omega,\omega\rangle ,
\]
so $\nabla\omega=0$ and $\langle W_k\omega,\omega\rangle\equiv0$. If $W_k>0$ everywhere this forces $\omega=0$, so $b_k(M)=0$ by Hodge theory, and $b_{n-k}(M)=0$ because $t_{n-k}=t_k$. This proves (i) and the first assertion of (ii). If $\Riem(g)\ge t_k$ and $b_k(M)\ne0$, there is a parallel $k$-form $\omega$ with $|\omega|\equiv1$, and \eqref{eq:main} gives $\frac12(\Scal-2t_k\lmax)\le\langle W_k\omega,\omega\rangle=0$, so $\Scal=2t_k\lmax$ everywhere.

Finally, the curvature operator of $S^k(1)\times S^{n-k}(1)$ has eigenvalue $1$ on $\Lambda^2TS^k\oplus\Lambda^2TS^{n-k}$, which has dimension $t_k$, and eigenvalue $0$ on the mixed $2$-forms. Thus $\Scal=2t_k$, $\lmax=1$ and $\Riem=t_k$ for this metric, and $\Riem(S^k\times S^{n-k})=t_k$ by (i).
\end{proof}

\begin{proof}[Proof of Corollary~\ref{cor:general}]
(i) Let $\Riem(g)>\binom{n-1}2=t_1$. Then $\Ric>0$ by Lemma~\ref{lem:partial}, so $\pi_1(M)$ is finite by Myers' theorem, and $b_k(M)=0$ for $1\le k\le n-1$ by Theorem~\ref{thm:vanishing}, since $t_k\le t_1$.

(ii) Let $M$ be the connected sum and $t=\min_it_{k_i}$. Since $t\le\binom{n-1}2$, \eqref{eq:sum} and Theorem~\ref{thm:vanishing} give $\Riem(M)\ge t$. Conversely, if $t=t_{k_1}$, then $b_{k_1}(M)\ne0$ and $\Riem(M)\le t$ by Theorem~\ref{thm:vanishing}.

(iii) $\Riem(S^2\times S^{n-2})=t_2=1+\binom{n-2}2$. If this were $\binom j2$, then $j\ge n-1$ and $\binom j2-\binom{n-2}2\ge\binom{n-1}2-\binom{n-2}2=n-2\ge2$, a contradiction.
\end{proof}

\begin{remark}\label{rem:upper}
Theorem~\ref{thm:vanishing} gives upper bounds for $\Riem$ that do not depend on the dimension restrictions of Section~\ref{sec:tori}. For instance, all Betti numbers $b_j$ of $S^{n-m}\times T^m$ with $j\le m$ are nonzero, so that
\[
\tbinom{n-m}2\ \le\ \Riem(S^{n-m}\times T^m)\ \le\ t_m(n)=\tbinom{n-m}2+\tbinom m2\qquad\text{for }1\le m\le n/2 ,
\]
in every dimension; the lower bound comes from Theorem~\ref{thm:L}(d). For $m=1$ the two bounds agree, and for $m=2$ they differ by $1$. In the same way, a closed symplectic manifold of dimension $2j$ has $\Riem\le t_j(2j)=j(j-1)$ when $j$ is even, and $\Riem\le t_{j-1}(2j)=j^2-j+1$ when $j$ is odd.
\end{remark}

\section{The range of the \texorpdfstring{$\Riem$}{Riem} functional}\label{sec:range}

In this section $M$ is a closed manifold of dimension $n\ge3$ that admits metrics of positive scalar curvature, and $\Rplus(M)$ is the space of such metrics with the $C^\infty$ topology. Since $\tr R=\frac12\Scal$, we have $\lmax\ge\Scal/(n(n-1))>0$ for $g\in\Rplus(M)$, so $\Riem>0$ on $\Rplus(M)$; moreover $\Riem$ is continuous on $\Rplus(M)$ \cite[Section~6.5]{L}.

\begin{remark}[Geometric deformations]\label{rem:geometric}
Two geometric constructions explain Theorem~\ref{thm:range}. Making them rigorous for every $M$ requires a surgery construction in families, which we do not pursue.

(1) \emph{Connected sum with a sphere.} Since $M\#S^n$ is diffeomorphic to $M$, one can attach to $(M,g)$, through a thin neck, a sphere carrying a path of metrics of positive scalar curvature that starts at the round metric and ends at metrics with small $\Riem$. On $S^3$, let $g_\varepsilon$ be the Berger metric obtained by multiplying the length of the Hopf fibres by $\varepsilon$. Its curvature operator has eigenvalues $\varepsilon^2,\varepsilon^2,4-3\varepsilon^2$, so that $\Scal=2(4-\varepsilon^2)$ and, for $1\le\varepsilon<2$, $\Riem(g_\varepsilon)=(4-\varepsilon^2)/\varepsilon^2$, which decreases from $3$ to $0$. On all odd-dimensional spheres, the geodesic spheres of complex hyperbolic space play the same role \cite[Proposition~6.4]{L}. On the neck, which is close to a round cylinder $S^{n-1}(r)\times I$, the ratio $\Scal/(2\lmax)$ is close to $\binom{n-1}2$, so that $\Riem$ of the connected sum is eventually governed by the sphere.

(2) \emph{Necks.} One can also insert a long neck $N\times[0,\ell]$, with $N=S^{n-1}(r)$, and then deform the metric $h$ of the cross-section. A product $(N\times\R,h+dt^2)$ satisfies $\Scal=\Scal_h$ and $\lmax=\lmax(h)$, so its ratio $\Scal/(2\lmax)$ is that of $(N,h)$, and Berger-type metrics on $N$ make it small when $n$ is even. For $n=3$, however, every metric on $S^2\times\R$ has ratio $1$, so that necks alone do not reach values below $1$.

The proof below avoids surgery. It pushes the conformal factor down by a sharply peaked bump function until the scalar curvature first vanishes. The bump is chosen anisotropic, so that the curvature operator does not vanish at that point.
\end{remark}

\begin{lemma}\label{lem:bump}
Let $g\in\Rplus(M)$. Then there is a continuous path $(g_s)_{0\le s<s_*}$ in $\Rplus(M)$, consisting of metrics conformal to $g$, with $g_0=g$ and $\Riem(g_s)\to0$ as $s\to s_*$.
\end{lemma}

\begin{proof}
Let $a_n=4(n-1)/(n-2)$, and let $L=-a_n\Delta+\Scal$ be the conformal Laplacian of $g$, where $\Delta=\tr\nabla^2$. For a positive function $u$, put $f=\frac2{n-2}\log u$ and $\hat g=u^{4/(n-2)}g=e^{2f}g$. Let $(e_i)$ be a $g$-orthonormal frame, and identify $\Lambda^2$ for the two metrics through $e_i\wedge e_j\mapsto e^{-2f}e_i\wedge e_j$. Then
\begin{equation}\label{eq:confR}
\hat R=e^{-2f}\bigl(R-D_T\bigr),\qquad T=\nabla^2f-df\otimes df+\tfrac12|df|^2g,
\end{equation}
where $T$ is regarded as a symmetric endomorphism and $D_T$ is as in Section~\ref{sec:prelim}. This is the operator form of the classical formula $\hat R=e^{2f}(R-g\cdot T)$ for the $(0,4)$ curvature tensors, regarded as double forms \cite[Chapter~1]{Be}. Taking traces, and using $\tr D_h=(n-1)\tr h$, one obtains
\begin{equation}\label{eq:confscal}
\Scal_{\hat g}=u^{-\frac{n+2}{n-2}}\,Lu .
\end{equation}

\emph{Step 1: choice of the bump.} Fix $q\in M$. Since $n\ge3$, $D_h=0$ forces $h=0$ (Section~\ref{sec:prelim}). Hence at most one symmetric endomorphism $K$ of $T_qM$ satisfies $R(q)=\frac{\Scal(q)}{2(n-1)}\,D_K$, and we can choose a positive definite $K_0$ with $\tr K_0=1$ and
\begin{equation}\label{eq:Rinfty}
R_\infty:=R(q)-\frac{\Scal(q)}{2(n-1)}\,D_{K_0}\ne0 .
\end{equation}
The choice $K_0=\frac1n\Id$ is admissible unless $R(q)$ is a multiple of the identity, in which case every $K_0\ne\frac1n\Id$ is. On a round sphere, for instance, the isotropic choice gives $R_\infty=0$, and the argument below fails: the anisotropy of the bump is essential. Note that $\tr R_\infty=\frac12\Scal(q)-\frac{\Scal(q)}{2(n-1)}(n-1)=0$.

Identify $T_qM$ with $\R^n$ by an orthonormal basis. Put $Q(y)=\langle K_0y,y\rangle$, let $\kappa>0$ be the smallest eigenvalue of $K_0$, and let $\chi\colon[0,\infty)\to[0,1]$ be smooth with $\chi=1$ on $[0,\frac12]$ and $\chi=0$ on $[1,\infty)$. For $c>0$ set $\tilde\psi(y)=\chi(|y|)\,e^{-cQ(y)}$. On $\{|y|\le\frac12\}$,
\[
\nabla^2\tilde\psi=e^{-cQ}\bigl(4c^2\,K_0y\otimes K_0y-2c\,K_0\bigr),\qquad -\Delta\tilde\psi=e^{-cQ}\bigl(2c-4c^2|K_0y|^2\bigr),
\]
so that $\nabla^2\tilde\psi(0)=-2c\,K_0$, $-\Delta\tilde\psi(0)=2c$, and $-\Delta\tilde\psi<2c$ for $0<|y|\le\frac12$. On $\{\frac12\le|y|\le1\}$ one has $|\Delta\tilde\psi|\le C(1+c^2)e^{-c\kappa/4}$, with $C$ depending only on $\chi$ and $n$; fix $c$ so large that this bound is less than $c$. Then $0\le\tilde\psi\le1$, $\tilde\psi$ vanishes for $|y|\ge1$, and $-\Delta\tilde\psi$ attains its maximum $2c$ only at $y=0$.

For $\rho>0$ smaller than the injectivity radius at $q$, let $\psi_\rho=\tilde\psi\bigl(\exp_q^{-1}(\cdot)/\rho\bigr)$ on the geodesic ball $B(q,\rho)$, extended by $0$. In normal coordinates $x=\rho y$ one has $g_{ij}=\delta_{ij}+O(|x|^2)$ and $\Gamma_{ij}^k=O(|x|)$; hence, uniformly for $|y|\le1$,
\begin{equation}\label{eq:scaling}
\rho^2\Delta_g\psi_\rho=\Delta\tilde\psi(y)+O(\rho),\qquad\rho^2\nabla^2_g\psi_\rho=\nabla^2\tilde\psi(y)+O(\rho),\qquad\rho\,|d\psi_\rho|=O(1).
\end{equation}

\emph{Step 2: the path.} Let $m_\rho=\max_M(L\psi_\rho/\Scal)$, attained at a point $p_\rho$. Since $L\psi_\rho=0$ outside $B(q,\rho)$ and $\Scal=\Scal(q)+O(\rho)$ on $B(q,\rho)$, \eqref{eq:scaling} gives
\[
\rho^2\,\frac{L\psi_\rho}{\Scal}=\frac{-a_n\,\Delta\tilde\psi(y)}{\Scal(q)}+O(\rho)\qquad\text{on }B(q,\rho).
\]
Therefore $\rho^2m_\rho=2c\,a_n/\Scal(q)+O(\rho)$, and $p_\rho=\exp_q(\rho\,y_\rho)$ with $-\Delta\tilde\psi(y_\rho)\ge2c-O(\rho)$, so that $y_\rho\to0$ as $\rho\to0$. Put $s_*=1/m_\rho$. Then $s_*=\rho^2\,\Scal(q)\,(2c\,a_n)^{-1}(1+O(\rho))$, and $s_*<\frac12$ for $\rho$ small. For $0\le s\le s_*$ let
\[
u_s=1-s\,\psi_\rho\ \ge\ \tfrac12,\qquad g_s=u_s^{4/(n-2)}g .
\]
Then $Lu_s=\Scal-s\,L\psi_\rho\ge\Scal\,(1-s\,m_\rho)$, which is positive for $s<s_*$. By \eqref{eq:confscal}, $(g_s)_{0\le s<s_*}$ is a continuous path in $\Rplus(M)$ with $g_0=g$, whereas $\Scal_{g_{s_*}}\ge0$ and $\Scal_{g_{s_*}}(p_\rho)=0$.

\emph{Step 3: the curvature at $p_\rho$.} Let $f=\frac2{n-2}\log u_{s_*}$. At $p_\rho$ we have $u_{s_*}=1+O(\rho^2)$, $du_{s_*}=-s_*\,d\psi_\rho=O(\rho)$ and, by \eqref{eq:scaling},
\[
\nabla^2u_{s_*}=-s_*\,\nabla^2_g\psi_\rho=-\frac{\Scal(q)}{2c\,a_n}\,\nabla^2\tilde\psi(y_\rho)+O(\rho).
\]
Since $\frac2{n-2}\cdot\frac1{a_n}=\frac1{2(n-1)}$ and $\nabla^2\tilde\psi(y_\rho)\to-2c\,K_0$, it follows that $f(p_\rho)\to0$, $df(p_\rho)\to0$ and $\nabla^2f(p_\rho)\to\frac{\Scal(q)}{2(n-1)}K_0$ as $\rho\to0$. By \eqref{eq:confR}, the curvature operator of $g_{s_*}$ at $p_\rho$ tends to $R_\infty$, which is nonzero by \eqref{eq:Rinfty}. Fix $\rho$ so small that the curvature operator $\hat R$ of $g_{s_*}$ at $p_\rho$ is nonzero. Its trace is $\frac12\Scal_{g_{s_*}}(p_\rho)=0$, so its largest eigenvalue $\Lambda$ is positive.

\emph{Step 4: conclusion.} As $s\to s_*$, $g_s\to g_{s_*}$ in the $C^\infty$ topology, so $\Scal_{g_s}(p_\rho)\to0$ and $\lmax(g_s)(p_\rho)\to\Lambda>0$. Hence
\[
\Riem(g_s)\le\frac{\Scal_{g_s}(p_\rho)}{2\lmax(g_s)(p_\rho)}\longrightarrow0 .\qedhere
\]
\end{proof}

\begin{proof}[Proof of Theorem~\ref{thm:range}]
Let $g\in\mathcal C$ and $\delta>0$. By Lemma~\ref{lem:bump}, there is a path in $\mathcal C$ from $g$ to a metric $g'$ with $\Riem(g')<\delta$. Since $\Riem$ is continuous, the intermediate value theorem shows that every value in $[\Riem(g'),\Riem(g)]$ is taken on $\mathcal C$. Hence $(0,\Riem(g)]\subset\Riem(\mathcal C)$ for every $g\in\mathcal C$, and so
\[
\Riem(\mathcal C)=\bigcup_{g\in\mathcal C}\,(0,\Riem(g)],
\]
which is $(0,R_{\mathcal C}]$ if $R_{\mathcal C}$ is attained in $\mathcal C$, and $(0,R_{\mathcal C})$ otherwise. In the same way,
\[
\Riem\bigl(\Rplus(M)\bigr)=\bigcup_{g\in\Rplus(M)}\,(0,\Riem(g)],
\]
which is $(0,\Riem(M)]$ if a $\Riem$-maximal metric exists, and $(0,\Riem(M))$ otherwise.
\end{proof}

\section{Maximal metrics at the values \texorpdfstring{$\binom{n-1}2$}{C(n-1,2)} and \texorpdfstring{$t_k$}{t\_k}}\label{sec:rigidity}

At the top value $N=\binom n2$, Theorem~\ref{thm:L}(a) shows that the $\Riem$-maximal metrics of a spherical space form are exactly its metrics of constant curvature. In this section we prove Theorem~\ref{thm:rigidity} and Corollary~\ref{cor:maximal}.

\subsection{The value \texorpdfstring{$\binom{n-1}2$}{C(n-1,2)}}

\begin{proof}[Proof of Theorem~\ref{thm:rigidity}(1)]
A metric with $\Riem(g)>\binom{n-1}2$ has $\Ric>0$ by Lemma~\ref{lem:partial}, hence finite fundamental group by Myers' theorem. So $\Riem(M)\le\binom{n-1}2$ if $\pi_1(M)$ is infinite.

Let $\pi_1(M)$ be infinite and $\Riem(g)\ge\binom{n-1}2$. Then $\Scal>0$, $\Scal\ge2\binom{n-1}2\lmax$ and $\Ric\ge0$ at every point. By Theorem~\ref{thm:CG}, the universal Riemannian cover is $Y\times\R^j$ with $Y$ compact, and $j\ge1$ because it is not compact. Let $n_i\ge2$ be the dimensions of the de Rham factors of $Y$, so that $\sum_in_i\le n-1$. By Lemma~\ref{lem:holonomy}(b), $\Scal\le2\sum_i\binom{n_i}2\lmax$, and $\sum_i\binom{n_i}2\le\binom{n-1}2$ with equality only for a single factor of dimension $n-1$. Hence $j=1$, $Y$ is irreducible of dimension $n-1\ge3$, and its curvature operator is $\lmax\Id$ at every point. By Schur's lemma $Y$ has constant curvature, which is positive, so $Y=S^{n-1}(r)$, and $(M,g)$ is the quotient of $S^{n-1}(r)\times\R$ by $\pi_1(M)$. Conversely, the curvature operator of $S^{n-1}(r)\times\R$ has the eigenvalue $r^{-2}$ with multiplicity $\binom{n-1}2$ and the eigenvalue $0$, so that $\Scal/(2\lmax)\equiv\binom{n-1}2$ on every quotient.
\end{proof}

\subsection{The equality case of Theorem~\ref{thm:vanishing}}
Put $\nu_\alpha=2t_k(\lmax-\mu_\alpha)$, where $R=\sum_\alpha\mu_\alpha\Xi_\alpha\otimes\Xi_\alpha$ in an orthonormal eigenbasis. Applying Lemma~\ref{lem:positive} to $Q=\Riem_{t_k}-(\Scal-2t_k\lmax)\Id=\sum_\alpha\nu_\alpha\Xi_\alpha\otimes\Xi_\alpha$, we obtain from \eqref{eq:identity} the exact form of \eqref{eq:main}: for $\varphi\in\Lambda^kV$,
\begin{equation}\label{eq:exact}
\langle W_k\varphi,\varphi\rangle=\tfrac12(\Scal-2t_k\lmax)|\varphi|^2+\sum_\alpha(\lmax-\mu_\alpha)\bigl(|\iota_{\Xi_\alpha}\varphi|^2+|\Xi_\alpha\wedge\varphi|^2\bigr).
\end{equation}
To exploit the equality case we use the Clifford product  \cite[Section~4]{La26}, which makes $\Lambda^\bullet V$ an algebra isomorphic to the Clifford algebra of $V$; we write it as juxtaposition. For $a\ne b$ one has $e_ae_b=e_a\wedge e_b$ and $(e_ae_b)^2=-1$. For $\Xi\in\Lambda^2V$ and $\varphi\in\Lambda^\bullet V$, the computation in the proof of \cite[Proposition~4.1]{La26} gives
\begin{equation}\label{eq:Cl}
\Xi\,\varphi=\Xi\wedge\varphi+\rho(\Xi)\varphi-\iota_\Xi\varphi,\qquad
\varphi\,\Xi=\Xi\wedge\varphi-\rho(\Xi)\varphi-\iota_\Xi\varphi .
\end{equation}
In particular the commutator $[\Xi,\Xi']=\Xi\,\Xi'-\Xi'\,\Xi$ of two $2$-forms is the $2$-form $2\rho(\Xi)\Xi'$, and $2\rho$ is an isomorphism of the Lie algebra $(\Lambda^2V,[\cdot,\cdot])$ onto $\so(V)$.

\begin{lemma}\label{lem:equality}
Let $n\ge5$ and $2\le k\le n-2$. Let $R$ be an algebraic curvature operator on $V$ with $\lmax>0$ and $\Scal=2t_k\lmax$, and let $\omega\in\Lambda^kV$ be nonzero with $W_k\omega=0$ and $\rho(R\,\Xi)\omega=0$ for every $\Xi\in\Lambda^2V$. Let $A=\{\Xi\in\Lambda^2V\colon\rho(\Xi)\omega=0\}$ be the stabilizer of $\omega$. Then:
\begin{enumerate}[label=\textup{(\alph*)}]
\item $R=\lmax P_A$, where $P_A$ is the orthogonal projection onto $A$, and $\dim A=t_k$;
\item $A$ is the fixed point set of an involutive automorphism $\sigma\ne\Id$ of the Lie algebra $\Lambda^2V\cong\so(V)$, and $\sigma=-\Id$ on $A^\perp$.
\end{enumerate}
\end{lemma}

\begin{proof}
Let $E_{\max}$ be the eigenspace of $R$ for $\lmax$ and $E_<$ its orthogonal complement. Let $B=\{\Xi\in\Lambda^2V\colon\Xi\wedge\omega=0,\ \iota_\Xi\omega=0\}$. The three terms in \eqref{eq:Cl} have degrees $k+2$, $k$ and $k-2$, so that $A=\{\Xi\colon\Xi\,\omega=\omega\,\Xi\}$ and $B=\{\Xi\colon\Xi\,\omega=-\omega\,\Xi\}$.

\emph{Step 1: $\Lambda^2V=A+B$.} Since $W_k\omega=0$ and $\Scal=2t_k\lmax$, formula \eqref{eq:exact} gives $\iota_{\Xi_\alpha}\omega=0$ and $\Xi_\alpha\wedge\omega=0$ whenever $\mu_\alpha<\lmax$, that is, $E_<\subset B$. Moreover $E_{\max}\subset\im R\subset A$ because $\lmax>0$. Hence $\Lambda^2V=E_{\max}\oplus E_<\subset A+B$.

\emph{Step 2: the involution.} For $\Xi,\Xi'\in B$ we have
\[
[\Xi,\Xi']\,\omega=-\Xi\,\omega\,\Xi'+\Xi'\omega\,\Xi=\omega\,\Xi\,\Xi'-\omega\,\Xi'\,\Xi=\omega\,[\Xi,\Xi'],
\]
so $[B,B]\subset A$; in the same way $[A,A]\subset A$ and $[A,B]\subset B$. Therefore $A\cap B$ is an ideal of $\Lambda^2V=A+B$. It is not all of $\Lambda^2V$: the Clifford square of $e_1e_2$ is $-1$, so $e_1e_2\,\omega\ne0$. As $\so(V)$ is simple for $n\ge5$, $A\cap B=0$. Thus $\Lambda^2V=A\oplus B$, and $\sigma=\Id_A\oplus(-\Id_B)$ is an involutive automorphism.

\emph{Step 3: the curvature operator.} Since $E_{\max}\subset A$, $E_<\subset B$ and $E_{\max}\oplus E_<=A\oplus B$, we get $E_{\max}=A$ and $E_<=B=A^\perp$. The operator $R$ preserves $E_<$, and $R(E_<)\subset\im R\cap E_<\subset A\cap B=0$. Hence $R=\lmax P_A$, and $t_k\lmax=\tr R=\lmax\dim A$. Finally $\sigma\ne\Id$ because $\dim A=t_k<N$.
\end{proof}

\begin{proof}[Proof of Theorem~\ref{thm:rigidity}(2)]
Let $M'$ be a finite cover of $M$ with $b_k(M')\ne0$. A metric on $M$ and its lift to $M'$ have the same $\Riem$, so $\Riem(M)\le\Riem(M')\le t_k$ by Theorem~\ref{thm:vanishing}. If the universal Riemannian cover of $(M,g)$ is $S^k(r)\times S^{n-k}(r)$, then $\Scal/(2\lmax)\equiv t_k$ and $\Riem(g)=t_k$.

Conversely, let $\Riem(g)\ge t_k$. Replacing $(M,g)$ by $M'$ with the lifted metric, we may assume $b_k(M)\ne0$. By Theorem~\ref{thm:vanishing}(ii) there is a parallel $k$-form $\omega$ with $|\omega|\equiv1$, and $\Scal=2t_k\lmax>0$ at every point. Fix $p\in M$, let $V=T_pM$, let $R$ be the curvature operator at $p$ and $\hol=\hol_p$ the holonomy algebra. Since $\omega$ is parallel, $\im R\subset\hol\subset A$, where $A$ is the stabilizer of $\omega_p$; and $W_k\omega=0$ by the Weitzenb\"ock formula, since $\omega$ is also harmonic. Lemma~\ref{lem:equality} applies and gives $R=\lmax P_A$, $\dim A=t_k$ and the involution $\sigma$; moreover $\hol=A$, since $A=\im R$.

Assume first $n\ne8$. Then every automorphism of $\so(V)$ is the conjugation by an element of $O(V)$ \cite[Chapter~X, \S3]{He}. So there is $\gamma\in O(V)$ with $\sigma(x\wedge y)=\gamma x\wedge\gamma y$, and $\sigma^2=\Id$ forces $\gamma^2=\pm\Id$.

\emph{Case $\gamma^2=-\Id$.} Then $\gamma$ is a complex structure on $V$ that commutes with $\rho(\Xi)$ for all $\Xi\in A=\hol$. It is invariant under the restricted holonomy group and extends to a parallel complex structure on the universal cover, which is therefore K\"ahler. By Lemma~\ref{lem:holonomy}(c), $\Scal\le n\lmax$. But $\Scal=2t_k\lmax\ge2t_{n/2}\lmax=\frac12n(n-2)\lmax>n\lmax$ for $n>4$, a contradiction.

\emph{Case $\gamma^2=\Id$.} Let $V=V_1\oplus V_2$ be the decomposition into the eigenspaces of $\gamma$. Then $A=\Lambda^2V_1\oplus\Lambda^2V_2$, both $V_i$ are nonzero since $\sigma\ne\Id$, and $\dim A=t_k$ gives $\dim V_1\in\{k,n-k\}$; we may assume $\dim V_1=k$. The restricted holonomy group is the connected group with Lie algebra $A$; it preserves $V_1$ and $V_2$. By the de Rham decomposition theorem \cite[10.43]{Be}, the universal Riemannian cover is a Riemannian product $M_1\times M_2$ with $\dim M_1=k$ and $\dim M_2=n-k$. The holonomy algebra at any other point is obtained by parallel transport, so it is $\Lambda^2TM_1\oplus\Lambda^2TM_2$ there, and $R=\lmax P_{\hol}$ at every point by the above. Hence the curvature operators of $M_1$ and $M_2$ are $\lmax\Id$. Both factors have dimension at least $2$, so $\lmax$ is, at each point $(x_1,x_2)$, the sectional curvature of every tangent plane of $M_1$ at $x_1$ and of $M_2$ at $x_2$. Therefore $\lmax$ is constant, and $M_1$, $M_2$ are complete, simply connected, of the same constant positive curvature: the universal cover is $S^k(r)\times S^{n-k}(r)$.

\emph{The case $n=8$.} Here $\so(8)$ has further automorphisms, and we argue as follows. By Cartan's classification of the involutions of $\so(8)$ \cite[Chapter~X, Table~V]{He}, the Lie algebra $A$ is isomorphic to $\so(j)\oplus\so(8-j)$ for some $1\le j\le4$ (the algebra $\un(4)$ is isomorphic to $\so(2)\oplus\so(6)$); these algebras have dimensions $21$, $16$, $13$, $12$. Since $\dim A=t_k(8)\in\{16,13,12\}$, we get $j\in\{2,3,4\}$ and $j\in\{k,8-k\}$.

If $A$ preserves a proper nonzero subspace $V_1$, put $V_2=V_1^\perp$. Then $A\subset\Lambda^2V_1\oplus\Lambda^2V_2$, so $A^\perp\supset V_1\wedge V_2$. For orthonormal $x,x'\in V_1$ and a unit vector $y\in V_2$, the bracket of $x\wedge y$ and $x'\wedge y$ in $\so(V)$ is $\pm x\wedge x'$. As $[A^\perp,A^\perp]\subset A$ by Lemma~\ref{lem:equality}(b), we get $\Lambda^2V_1\subset A$, and likewise $\Lambda^2V_2\subset A$. Hence $A=\Lambda^2V_1\oplus\Lambda^2V_2$, and we conclude as in the case $\gamma^2=\Id$.

Suppose that $A$ acts irreducibly on $V$. If $j=2$, the centre of $A$ is spanned by an element $z$; then $\rho(z)^2$ is symmetric and commutes with $A$, so $\rho(z)^2=-c^2\Id$ with $c>0$, and $c^{-1}\rho(z)$ is a complex structure commuting with $\hol=A$, which is excluded as in the case $\gamma^2=-\Id$. If $j=4$, then $A\cong\mathfrak{su}(2)^{\oplus4}$ and each summand acts nontrivially; an irreducible summand of $V\otimes\mathbb C$ is then a tensor product of four nontrivial representations of $\mathfrak{su}(2)$, of dimension at least $16$, which is impossible. If $j=3$, then $k\in\{3,5\}$ and $A\cong\mathfrak{sp}(1)\oplus\mathfrak{sp}(2)$; an irreducible summand of $V\otimes\mathbb C$ is $W_1\otimes W_2$ with $\dim W_1\ge2$ and $\dim W_2\ge4$, so $V\otimes\mathbb C=\mathbb C^2\otimes\mathbb C^4$ with the standard representations. Then $-1\in Sp(1)$ acts as $-\Id$ on $V$, so $-\Id$ belongs to the connected group with Lie algebra $A$, which fixes $\omega$. This is impossible, because $-\Id$ acts on $\Lambda^kV$ as $(-1)^k=-1$.
\end{proof}

\begin{remark}\label{rem:dim4}
For $n=4$ and $k=2$ the algebra $\so(4)$ is not simple, and Step~2 of Lemma~\ref{lem:equality} fails: for a self-dual $\omega$ one finds $A\cap B=\Lambda^-$. This is what makes room for $(\CP^2,g_{FS})$, the second $\Riem$-maximal model at the value $2$ in dimension four \cite{La4}.
\end{remark}

\subsection{Proof of Corollary~\ref{cor:maximal}}
(a) The manifold $S^k\times S^{n-k}$ is simply connected, $b_k\ne0$ and $\Riem=t_k$ by Theorem~\ref{thm:vanishing}. So the claim is Theorem~\ref{thm:rigidity}(2).

(b) Let $M=\#_r(S^k\times S^{n-k})$. Then $\Riem(M)=t_k$ by Corollary~\ref{cor:general}(ii), $M$ is simply connected and $b_k(M)\ne0$. By Theorem~\ref{thm:rigidity}(2), a $\Riem$-maximal metric would make $M$ isometric to $S^k(\rho)\times S^{n-k}(\rho)$; this is impossible for $r\ge2$, since $b_k(M)=r\,b_k(S^k\times S^{n-k})$.

(c) Let $M=\#_r(S^{n-1}\times S^1)$. Then $\Riem(M)=\binom{n-1}2$ by Corollary~\ref{cor:general}(ii), and $\pi_1(M)$ is a free group of rank $r$. By Theorem~\ref{thm:rigidity}(1), a $\Riem$-maximal metric would identify $\pi_1(M)$ with a discrete group $\Gamma$ of isometries of $S^{n-1}(\rho)\times\R$ acting cocompactly. The isometry group is $O(n)\times\mathrm{Isom}(\R)$; the projection of $\Gamma$ to $\mathrm{Isom}(\R)$ has finite kernel and a discrete cocompact image, which contains $\Z$ with finite index. So $\Gamma$ is virtually cyclic, which a free group of rank $r\ge2$ is not. \qed

\begin{remark}[Einstein metrics]\label{rem:einstein}
The $\Riem$-maximal metrics of Theorem~\ref{thm:rigidity} are in general not Einstein. Those in part (1) never are, because of the flat factor. In part (2), the Ricci tensor of $S^k(r)\times S^{n-k}(r)$ has the eigenvalues $(k-1)/r^2$ and $(n-k-1)/r^2$, so that this metric is Einstein only if $n=2k$. Let now $2\le k<n-k$. By Corollary~\ref{cor:maximal}(a), no $\Riem$-maximal metric on $S^k\times S^{n-k}$ is Einstein. On the other hand, $S^k(r_1)\times S^{n-k}(r_2)$ is Einstein if $(k-1)/r_1^2=(n-k-1)/r_2^2$. Then $r_1<r_2$ and $\lmax=r_1^{-2}$, and this Einstein metric has
\[
\Riem=\binom k2+\binom{n-k}2\,\frac{k-1}{n-k-1}=\frac{(k-1)\,n}2=t_k-\frac{(n-k)(n-2k)}2<t_k .
\]
For $S^2\times S^3$ this is $\frac52$, whereas $\Riem(S^2\times S^3)=4$. In dimension four the situation is different: if $\Riem(M)\ge2$ and $\pi_1(M)$ is finite, then every $\Riem$-maximal metric on $M$ is Einstein \cite{La4}.
\end{remark}

\section{The values \texorpdfstring{$\binom{n-m}2$}{C(n-m,2)}: products with tori}\label{sec:tori}

\subsection{Warped products with small spherical fibres}
The metrics in parts (3) and (4) of Theorem~\ref{thm:tori} are warped products over a base $B$ whose fibres are small round spheres. For such metrics the largest eigenvalue of the curvature operator is carried by the fibres, and the ratio $\Scal/(2\lmax)$ can be computed exactly. We write $\Delta=\tr\nabla^2$.

\begin{lemma}\label{lem:warped}
Let $(B,g_B)$ be a closed Riemannian manifold of dimension $m$, let $f$ be a positive function on $B$, and let $k\ge2$. For $\varepsilon>0$ consider the metric $g_\varepsilon=g_B+\varepsilon^2f^2g_{S^k}$ on $B\times S^k$, and put
\[
\sigma_\varepsilon=\frac{1-\varepsilon^2|df|^2}{\varepsilon^2f^2},\qquad E=\tfrac12\Scal_B-k\,\frac{\Delta f}{f},
\]
where the norm, the Laplacian and the scalar curvature are those of $g_B$.
\begin{enumerate}[label=\textup{(\alph*)}]
\item With respect to the decomposition of $\Lambda^2T(B\times S^k)$ into $\Lambda^2TB$, the mixed forms $TB\wedge TS^k\cong TB\otimes TS^k$ and $\Lambda^2TS^k$, the curvature operator of $g_\varepsilon$ is
\[
R=R_B\ \oplus\ \bigl(-f^{-1}\nabla^2f\otimes\Id\bigr)\ \oplus\ \sigma_\varepsilon\Id .
\]
In particular $\frac12\Scal=E+\binom k2\sigma_\varepsilon$, and there is $\varepsilon_0>0$ such that $\lmax=\sigma_\varepsilon$ at every point for $0<\varepsilon\le\varepsilon_0$.
\item For $0<\varepsilon\le\varepsilon_0$,
\[
\frac{\Scal}{2\lmax}=\binom k2+\frac{E}{\sigma_\varepsilon}.
\]
Hence $\Riem(g_\varepsilon)>\binom k2$ if $E>0$ on $B$, and $\Scal=2\binom k2\lmax$ at every point if $E\equiv0$.
\item If $g_B=e^{2u}g_0$ for a metric $g_0$ and a function $u$ on $B$, and $f=e^{-(m-1)u/k}$, then
\[
E=e^{-2u}\Bigl(\tfrac12\Scal_{g_0}+c_{m,k}\,|du|^2_{g_0}\Bigr),\qquad c_{m,k}=(m-1)\Bigl(\frac{m-2}2-\frac{m-1}k\Bigr).
\]
\end{enumerate}
\end{lemma}

\begin{proof}
(a) This is the formula for the curvature of a warped product with warping function $\varepsilon f$ and fibre the unit sphere \cite[Chapter~7, Proposition~42]{ON}: $R$ coincides with $R_B$ on $\Lambda^2TB$, it maps $x\wedge v$ to $-f^{-1}(\nabla^2_xf)\wedge v$ for $x$ tangent to $B$ and $v$ tangent to the fibre, and it is multiplication by $(1-|d(\varepsilon f)|^2)/(\varepsilon f)^2$ on $\Lambda^2TS^k$. The trace of the middle block is $-k\Delta f/f$. The first two blocks do not depend on $\varepsilon$, whereas $\sigma_\varepsilon\ge(\varepsilon^{-2}-\max|df|^2)/\max f^2$ tends to infinity as $\varepsilon\to0$.

(b) follows from (a), since $B$ is compact.

(c) Let $\varphi=\log f=-(m-1)u/k$. Under the conformal change $g_B=e^{2u}g_0$ one has \cite[1.159]{Be}
\begin{align*}
\Scal_B&=e^{-2u}\bigl(\Scal_{g_0}-2(m-1)\Delta_0u-(m-1)(m-2)|du|_0^2\bigr),\\
\Delta\varphi&=e^{-2u}\bigl(\Delta_0\varphi+(m-2)\langle du,d\varphi\rangle_0\bigr),
\end{align*}
and $\Delta f/f=\Delta\varphi+|d\varphi|^2$ with $|d\varphi|^2=e^{-2u}|d\varphi|_0^2$. Substituting $\varphi=-(m-1)u/k$, the terms containing $\Delta_0u$ cancel, and the coefficient of $e^{-2u}|du|_0^2$ is $-\frac12(m-1)(m-2)+(m-1)(m-2)-(m-1)^2/k=c_{m,k}$.
\end{proof}

For $m\ge2$, the constant $c_{m,k}$ is positive if and only if $k(m-2)>2(m-1)$, and it vanishes exactly for $(m,k)=(3,4)$ and $(4,3)$. In terms of $n=m+k$: for $n\le6$ it is negative; for $n=7$ it vanishes for $m\in\{3,4\}$ and is negative otherwise; and for $n\ge8$ it is positive for all $3\le m\le n-3$. With $g_0$ flat on $T^m$ and $F=f$, the metrics of Lemma~\ref{lem:warped}(c) are $F^{-2k/(m-1)}g_0+\varepsilon^2F^2g_{S^k}$, the metrics of Xu \cite[Theorem~1.4]{Xu}; there it is shown that $C_m\ge0$ if $c_{m,k}\ge0$ and $\varepsilon$ is small.

\subsection{Proof of Theorem~\ref{thm:tori}}

\begin{proof}
(1) A metric with $\Riem(g)>\binom{n-m}2$ has $C_m>0$ by Lemma~\ref{lem:partial}(a), which contradicts Theorem~\ref{thm:BHJ}.

(2) Let $\Riem(g)\ge\binom{n-m}2$. Then $\Scal>0$, $\Scal\ge2\binom{n-m}2\lmax$ and $C_m\ge0$ by Lemma~\ref{lem:partial}(a). By Theorem~\ref{thm:CKL}, $(N,g)$ is isometrically covered by a Riemannian product $Y\times\R^m$ with $Y$ compact of dimension $n-m$. By Lemma~\ref{lem:holonomy}(b), $\Scal\le2\binom{n-m}2\lmax$ on this product, so equality holds at every point and the curvature operator of $Y$ is $\lmax\Id$. If $n-m\ge3$, Schur's lemma shows that $Y$ has constant positive curvature, and its universal cover is $S^{n-m}(r)$. If $n-m=2$, then $Y$ is a compact surface of positive Gauss curvature, covered by a sphere $(S^2,h)$. Conversely, on $S^{n-m}(r)\times\R^m$ and on $(S^2,h)\times\R^{n-2}$ with $K_h>0$ the ratio $\Scal/(2\lmax)$ is identically $\binom{n-m}2$.

(3) Let $(m,k)=(3,4)$ or $(4,3)$, let $g_0$ be a flat metric on $T^m$, and put $u=-\frac k{m-1}\log F$, so that $e^{2u}g_0$ is $F^{-4}g_0$, respectively $F^{-2}g_0$, and $f=e^{-(m-1)u/k}=F$. Since $c_{m,k}=0$ and $g_0$ is flat, Lemma~\ref{lem:warped}(c) gives $E\equiv0$. By Lemma~\ref{lem:warped}(b), $\Scal=2\binom k2\lmax$ at every point when $\varepsilon\le\varepsilon_0$; hence $\Riem(g_\varepsilon)=\binom k2$, which is $\Riem(T^m\times S^k)$ by part~(1). So $g_\varepsilon$ is $\Riem$-maximal. Let $F$ be nonconstant. At the points of $T^m$ where $F$ is maximal or minimal, $dF=0$ and $\sigma_\varepsilon=\varepsilon^{-2}F^{-2}$ takes two different values; thus $\Scal=2\binom k2\sigma_\varepsilon$ is not constant, and $g_\varepsilon$ is not locally homogeneous. Moreover, $\Delta F$ has integral zero and does not vanish identically, so $\nabla^2F$ has a positive eigenvalue at some point; by Lemma~\ref{lem:warped}(a), the curvature operator has a negative eigenvalue there.

(4) Let $B$ be a closed manifold of dimension $m\ge3$ and $k>2(m-1)/(m-2)$, so that $c=c_{m,k}>0$. Let $v$ be a Morse function on $B$, and let $g_0$ be a metric on $B$ whose scalar curvature is positive on a neighbourhood $U$ of the critical points of $v$; for instance, $g_0$ may be chosen round on small coordinate balls around these finitely many points. On $B\setminus U$ we have $|dv|_{g_0}\ge\delta>0$, so $\frac12\Scal_{g_0}+c\,T^2|dv|^2_{g_0}>0$ on $B$ if $T$ is large enough. Lemma~\ref{lem:warped}(c), applied with $u=Tv$, gives a metric $g_B$ and a function $f$ with $E>0$, and Lemma~\ref{lem:warped}(b) gives $\Riem(g_\varepsilon)>\binom k2$ for small $\varepsilon$. For $B=T^m$ and $k=n-m$, the condition on $k$ holds whenever $n\ge8$ and $3\le m\le n-3$.
\end{proof}

\begin{remark}\label{rem:xu}
On tori one can stay closer to Xu's metrics. Let $g_0$ be flat on $T^m$ and $c_{m,k}>0$. For a nonconstant $u$, the metric $g_B=e^{2u}g_0$ and $f=e^{-(m-1)u/k}$ satisfy $-k\Delta f+\frac12\Scal_Bf=Ef\ge0$ with $E=c_{m,k}e^{-2u}|du|_0^2\not\equiv0$. Hence the first eigenvalue $\lambda_1$ of the operator $-k\Delta+\frac12\Scal_B$ on $(T^m,g_B)$ is positive, and replacing $f$ by a positive first eigenfunction $\psi$ gives $E\equiv\lambda_1$. For the metric $g_B+\varepsilon^2\psi^2g_{S^k}$ one then has $\Scal/(2\lmax)=\binom k2+\lambda_1/\sigma_\varepsilon$ exactly.
\end{remark}

\begin{remark}[The macroscopic dimension conjecture of \cite{L}]\label{rem:macro}
In \cite[Section~2.2.4]{L} it is conjectured that, for a closed $n$-manifold $M$ and $1\le d\le n-1$, the inequality $\Riem(M)>\binom{n-d}2$ implies that the universal cover of $M$ has macroscopic dimension less than $d$. For $d=n-1$ this is Gromov's conjecture \cite{Gr}; the cases $d=1$, and $d=2$ with $n\le5$, are verified in \cite[Section~2.2.4]{L}; and for $M=X\times T^d$ and $n\le7$ it is consistent with Theorem~\ref{thm:tori}(1). However, the universal cover of $S^{n-d}\times T^d$ is $S^{n-d}\times\R^d$ with a periodic metric, and it has macroscopic dimension $d$ \cite{Gr}. By Theorem~\ref{thm:tori}(4), the conjecture therefore fails for every $n\ge8$ and every $3\le d\le n-3$. It should be restricted to $n\le7$.
\end{remark}

\begin{example}[No maximal metric]\label{ex:S3Sigma}
Let $\Sigma_\gamma$ be a closed orientable surface of genus $\gamma\ge1$. A map of degree one $\Sigma_\gamma\to T^2$ and Theorem~\ref{thm:tori}(1), together with Theorem~\ref{thm:L}(d), give $\Riem(S^3\times\Sigma_\gamma)=3$. By Theorem~\ref{thm:tori}(2), a $\Riem$-maximal metric on $S^3\times\Sigma_\gamma$ has universal cover $S^3(r)\times\R^2$. Then $\pi_1(\Sigma_\gamma)$ acts on it freely and cocompactly by isometries, and it projects onto a discrete cocompact group of isometries of $\R^2$, which is virtually $\Z^2$; the projection is injective, because its kernel is finite and $\pi_1(\Sigma_\gamma)$ is torsion-free. Hence $\gamma=1$: for $\gamma\ge2$, the manifold $S^3\times\Sigma_\gamma$ has $\Riem=3$ and no $\Riem$-maximal metric.
\end{example}

\begin{remark}\label{rem:seven}
In dimension seven, Theorem~\ref{thm:tori}(3) shows that the conclusion of Theorem~\ref{thm:tori}(2) fails for $m\in\{3,4\}$. For $m=1$ it holds in every dimension, by Theorem~\ref{thm:rigidity}(1). For $n=7$ and $m\in\{2,5\}$ we do not know whether every $\Riem$-maximal metric on $S^{7-m}\times T^m$ is covered by a Riemannian product with a flat factor; within the warped products of Lemma~\ref{lem:warped}(c) over a flat torus this is the case, since $c_{m,k}<0$.
\end{remark}

\begin{remark}[Aspherical factors]\label{rem:aspherical}
Let $n\in\{5,6\}$ and $1\le m\le n-2$, and let $B$ be a closed aspherical manifold of dimension $m$. Then
\[
\Riem(S^{n-m}\times B)=\tbinom{n-m}2 .
\]
Indeed, the universal cover of $S^{n-m}\times B$ has the homology of $S^{n-m}$. By a theorem of Mazurowski, Wang and Yao \cite[Theorem~4]{MWY}, a closed $n$-manifold whose universal cover has no homology in degrees larger than $n-m$ carries no metric with $C_m>0$. So $\Riem(S^{n-m}\times B)\le\binom{n-m}2$ by Lemma~\ref{lem:partial}(a), and the opposite inequality is Theorem~\ref{thm:L}(d). For example, $\Riem(S^2\times B)=1$ and $\Riem(S^3\times B)=3$ for every closed aspherical $3$-manifold $B$. If $b_1(B)=0$, these products are not covered by Theorem~\ref{thm:tori}(1) with $m=3$, because a map of nonzero degree is injective in real cohomology.
\end{remark}

\section{Remarks and open questions}\label{sec:questions}

\subsection{Above the value \texorpdfstring{$\binom{n-1}2$}{C(n-1,2)}}\label{sec:qtop}
Let $n\ge5$ and $\Riem(M)>\binom{n-1}2$. By Corollary~\ref{cor:general}(i), $\pi_1(M)$ is finite and $M$ is a rational homology sphere. If moreover $\Riem(M)>N-4$, or if $\Riem(M)=N-4$ is attained, then $M$ carries a metric of positive isotropic curvature (Lemma~\ref{lem:partial} and Proposition~\ref{prop:threshold}), so its universal cover is homeomorphic to $S^n$ by Theorem~\ref{thm:MM}; it is diffeomorphic to $S^n$ if $n\in\{5,6\}$, where there are no exotic spheres \cite{KM}, and if $n\ge12$, by Brendle's classification \cite{Br19}. Finally $\Riem(M)>N-2$ forces $M$ to be a spherical space form (Theorem~\ref{thm:L}(b)). In dimension five $N-4=\binom{n-1}2=6$, so that
\[
\Riem(M^5)>6\ \Longrightarrow\ \text{the universal cover of $M$ is diffeomorphic to $S^5$.}
\]
The value $N-2$ itself is never attained by a $\Riem$-maximal metric when $n\ge5$. Indeed, by \cite[Theorem~D(2)]{L} such a metric would be locally symmetric or have a reducible universal cover. In both cases its holonomy algebra $\hol$ is a proper subalgebra of $\so(n)$; in the first case because a locally symmetric metric whose holonomy algebra is $\so(n)$ has constant curvature. By Lemma~\ref{lem:subalgebra} it has codimension at least $n-1$, and Lemma~\ref{lem:holonomy}(a) gives $\Riem(g)\le\binom{n-1}2<N-2$.

\begin{question}\label{q:top}
Let $n\ge5$. Is every closed $n$-manifold with $\Riem(M)>\binom{n-1}2$ a spherical space form? In dimension four this is true \cite{La4}.
\end{question}

\subsection{Symmetric spaces}\label{sec:qsym}
Let $G/K$ be an irreducible symmetric space of compact type with $K$ simple. Its curvature operator is $K$-invariant, vanishes on the orthogonal complement of the holonomy algebra $\mathfrak k\subset\Lambda^2$, and is a positive multiple of the identity on $\mathfrak k$ by Schur's lemma. Hence the symmetric metric has $\Riem=\dim K$; examples are $S^n$, the Wu manifold $SU(3)/SO(3)$ with $\Riem=3$, and a compact simple Lie group $K$ with a bi-invariant metric, with $\Riem=\dim K$. For the Fubini--Study metrics of $\CP^j$ and $\HP^j$ one has $\Riem=j$ and $\Riem=2j+4$ \cite[Example~1.1]{L}. The symmetric metric is $\Riem$-maximal on $S^n$, on $S^k\times S^{n-k}$ (Theorem~\ref{thm:rigidity}), on $S^{n-1}\times S^1$, and on $\CP^2$ \cite{La4}.

The symmetric metric is not always $\Riem$-maximal. Let $L_u\in SO(8)$ be the left multiplication by a unit octonion $u$, and let $SO(7)\subset SO(8)$ be the stabilizer of the octonion $1$. Since $L_u(1)=u$, the map $(u,A)\mapsto L_uA$ is a diffeomorphism of $S^7\times SO(7)$ onto $SO(8)$. The product of a round metric on $S^7$ and a bi-invariant metric on $SO(7)$, scaled so that both have the same $\lmax$, has $\Riem=\binom72+\dim SO(7)=42$. So $\Riem(SO(8))\ge42$, whereas the bi-invariant metric on $SO(8)$ has $\Riem=28$. We do not know whether the latter is a strict local maximum of the functional $\Riem$, up to scaling and diffeomorphisms; numerical tests suggest that it is.

\begin{question}\label{q:CP}
Is the Fubini--Study metric $\Riem$-maximal on $\CP^j$ when $j\ge3$? In other words, is $\Riem(\CP^j)=j$?
\end{question}

What we know is the following. Every K\"ahler metric on $\CP^j$ has $\Riem\le j$ (Lemma~\ref{lem:holonomy}(c)), and Remark~\ref{rem:upper} gives $j\le\Riem(\CP^j)\le j(j-1)$ for $j$ even and $j\le\Riem(\CP^j)\le j^2-j+1$ for $j$ odd; for $\CP^3$ this is $3\le\Riem(\CP^3)\le7$. As a test we computed $\Riem$ for the $Sp(2)$-invariant metrics $g_s$ on $\CP^3=Sp(2)/(Sp(1)\times U(1))$ obtained from the Fubini--Study metric by rescaling the fibres of the twistor fibration $\CP^3\to S^4$: numerically, $\Riem(g_s)\le3$ with equality only for the Fubini--Study metric, and the nearly K\"ahler metric of this family has $\Riem=30/11$. For the Wu manifold $W=SU(3)/SO(3)$ we have $3\le\Riem(W)\le6$: the upper bound holds because $\pi_2(W)=\Z/2$, so that $W$ carries no metric of positive isotropic curvature (Theorem~\ref{thm:MM} and Lemma~\ref{lem:partial}); by Proposition~\ref{prop:threshold}, no metric on $W$ has $\Riem=6$.

\subsection{Products with tori}\label{sec:qtori}
For $n\ge8$ and $3\le m\le n/2$, Theorem~\ref{thm:tori}(4) and Remark~\ref{rem:upper} give
\[
\tbinom{n-m}2<\Riem(S^{n-m}\times T^m)\le\tbinom{n-m}2+\tbinom m2 ;
\]
for instance $6<\Riem(S^4\times T^4)\le12$. All the values of $\Riem(M)$ that are known so far are integers.

\begin{question}\label{q:tori}
What is $\Riem(S^{n-m}\times T^m)$ for $n\ge8$ and $3\le m\le n-3$? Is it an integer? Is $\Riem(S^{n-2}\times T^2)=\binom{n-2}2$ for $n\ge8$?
\end{question}

For $m=2$ the two bounds of Remark~\ref{rem:upper} differ by $1$, and the warped products of Lemma~\ref{lem:warped} over a $2$-torus never have $E>0$: since $\int_{T^2}\Scal_B=0$ and $\int\Delta f/f=\int|df|^2/f^2$, the integral of $E$ is nonpositive.

\subsection{Dimension five}\label{sec:qfive}
We collect what the results of this paper give for closed $5$-manifolds, where $N=10$, $t_1=6$ and $t_2=4$.
\begin{itemize}[leftmargin=2em]
\item $\Riem(M)=10$ for spherical space forms, and $\Riem(M)\in[0,8]$ otherwise; if $\Riem(M)>6$, the universal cover of $M$ is diffeomorphic to $S^5$ (Section~\ref{sec:qtop}).
\item If $\pi_1(M)$ is infinite, then $\Riem(M)\le6$, with equality for the connected sums of quotients of $S^4\times\R$ and spherical space forms that have infinite fundamental group, by \eqref{eq:sum}; a metric realizes the value $6$ only on the quotients of $S^4(r)\times\R$ themselves (Theorem~\ref{thm:rigidity}(1)).
\item If $b_2(M)\ne0$, then $\Riem(M)\le4$; the value $4$ is the one of $S^2\times S^3$ and of the connected sums $\#_r(S^2\times S^3)$, and a metric realizes it only on quotients of $S^2(r)\times S^3(r)$ (Theorem~\ref{thm:rigidity}(2)).
\item If $\pi_1(M)$ is not virtually free, then $\Riem(M)\le3$: a metric with $\Riem(g)>3$ has positive bi-Ricci curvature $C_2$ by Lemma~\ref{lem:partial}(a), and Ma \cite[Theorem~1.6]{Ma} shows that $\pi_1(M)$ is then virtually free. The value $3$ is the one of $S^3\times T^2$ and of $S^3\times\Sigma_\gamma$, and the value $1$ is the one of $S^2\times T^3$ (Theorem~\ref{thm:tori}).
\end{itemize}
A simply connected closed $5$-manifold with positive scalar curvature has $\Riem\ge1$ \cite[Theorem~B$'$]{L}. Here are two manifolds for which we do not know the value. The nontrivial $S^3$-bundle over $S^2$ is obtained from $S^5$ by a surgery on an embedded circle, so that its $\Riem$ lies in $[3,4]$ by Theorem~\ref{thm:L}(c) and Theorem~\ref{thm:vanishing}; since it is simply connected and not diffeomorphic to $S^2\times S^3$, no metric on it has $\Riem=4$ (Theorem~\ref{thm:rigidity}(2)). For the Wu manifold the results above give $3\le\Riem\le6$. For $S^2\times S^2\times S^1$ they give $2\le\Riem\le4$; in this case the value is $2$, as we shall show in a separate paper.

\begin{question}\label{q:five}
Determine $\Riem$ for the nontrivial $S^3$-bundle over $S^2$ and for $SU(3)/SO(3)$. Is there a closed $5$-manifold with $0<\Riem(M)<1$, or with $\Riem(M)\in(6,8]$?
\end{question}

The first part of the last question is asked in \cite[Section~6.4]{L} in all dimensions.

\subsection{Dimensions six and seven}\label{sec:qsix}
In dimension six the value $6$ is realized by two different kinds of $\Riem$-maximal metrics: the quotients of $S^3(r)\times S^3(r)$, on manifolds with $b_3\ne0$ (Theorem~\ref{thm:rigidity}(2)), and the quotients of $S^4(r)\times\R^2$, on $S^4\times T^2$ (Theorem~\ref{thm:tori}(2)). In the same way the values $10$, $7$, $3$ and $1$ are realized only by quotients of $S^5(r)\times\R$, $S^2(r)\times S^4(r)$, $S^3(r)\times\R^3$ and $(S^2,h)\times\R^4$ on the manifolds covered by Theorems~\ref{thm:rigidity} and~\ref{thm:tori}. In dimension seven the picture changes at the values $6$ and $3$, where $S^4\times T^3$ and $S^3\times T^4$ carry, besides the quotients of $S^4(r)\times\R^3$ and $S^3(r)\times\R^4$, the warped metrics of Theorem~\ref{thm:tori}(3). These form an infinite-dimensional family, parametrized by the function $F$, and each of them has $\Scal/(2\lmax)$ constant, as the locally symmetric models do.

\begin{question}\label{q:seven}
Describe all $\Riem$-maximal metrics on $S^4\times T^3$ and on $S^3\times T^4$. Is every $\Riem$-maximal metric on $S^5\times T^2$ and on $S^2\times T^5$ covered by a Riemannian product with a flat factor?
\end{question}

\end{document}